\documentclass[11pt,a4paper,oneside]{amsart}
\usepackage[margin=25mm]{geometry}
\usepackage{amsmath,amssymb,mathtools}
\usepackage{mathrsfs}
\usepackage{booktabs,tabularx,array}
\usepackage{xcolor}
\usepackage[expansion=false]{microtype}
\usepackage{hyperref}
\hypersetup{
  colorlinks=true,
  linkcolor=blue!45!black,
  citecolor=blue!45!black,
  urlcolor=blue!45!black,
  pdftitle={Uniform decay and scattering for nonlinear Dirac equations in two and three dimensions},
  pdfauthor={Chumeng Wang and Yunlong Zang}
}
\newcolumntype{Y}{>{\raggedright\arraybackslash}X}
\newcolumntype{P}[1]{>{\raggedright\arraybackslash}p{#1}}
\allowdisplaybreaks[2]
\numberwithin{equation}{section}
\newtheorem{theorem}{Theorem}[section]
\newtheorem{proposition}[theorem]{Proposition}
\newtheorem{lemma}[theorem]{Lemma}
\newtheorem{corollary}[theorem]{Corollary}
\theoremstyle{remark}
\newtheorem{remark}[theorem]{Remark}
\newcommand{\R}{\mathbb R}
\newcommand{\C}{\mathbb C}
\newcommand{\Z}{\mathcal Z}
\newcommand{\D}{\mathscr D}
\newcommand{\Eh}{E^H_N}
\newcommand{\Ee}{E^{\mathrm{ext}}_N}
\newcommand{\Fn}{\mathfrak F_N}
\newcommand{\GN}{G_N}
\newcommand{\calB}{\mathcal B_N}
\newcommand{\intint}{\mathcal I}
\newcommand{\ext}{\mathcal O}
\newcommand{\la}[1]{\langle #1\rangle}
\newcommand{\bpsi}{\bar\psi}
\newcommand{\dd}{\,\mathrm d}
\newcommand{\op}{\mathcal N_n}
\title[Uniform nonlinear Dirac estimates]{Uniform decay and scattering for nonlinear Dirac equations in two and three dimensions}

\author[C. Wang]{Chumeng Wang}
\address{School of Mathematics, Yangzhou University, 225002 Yangzhou, China}
\email{wangchumeng1@163.com}

\author[Y. Zang]{Yunlong Zang}
\address{School of Mathematics, Yangzhou University, 225002 Yangzhou, China}
\email{zangyunlong12@mails.ucas.ac.cn}
\thanks{Corresponding author: Yunlong Zang.}


\begin{document}

\begin{abstract}
We establish uniform-in-mass global existence, pointwise decay and linear
scattering for small, polynomially localized data for nonlinear Dirac equations
in $1+2$ and $1+3$ dimensions, without any support restriction. In three
spatial dimensions the source is an arbitrary fixed mixture of scalar and
pseudoscalar quadratic channels with constant output spinors; in two dimensions
it is the cubic Soler interaction. The proof is a direct first-order
physical-space argument combining the positive Dirac current on truncated
hyperboloids with a weighted exterior current. Their interface fluxes at
$t-r=1$ cancel exactly, even for nonzero interface traces. Uniform control
of all outgoing cones gives a trace estimate for the incoming
characteristic component, including an additional exterior localization
factor. For $N\ge12$, the resulting global bounds control $H^N$ uniformly
for $m\in[0,1]$, give pointwise decay for commuted fields through order
$N-3$, and yield linear scattering in $H^{N-3}$ with remainder
$O(\varepsilon^{p_n}t^{-1/2})$, where $p_3=2$ and $p_2=3$.
For a fixed datum and fixed couplings, we also obtain a quantitative
$1/2$-H\"older modulus for the scattering state in $H^{N-3}$ between
arbitrary masses in $[0,1]$, with prefactor $O(\varepsilon^{p_n})$.
A two-level estimate for the mass difference, based on local current
bounds, proves this modulus without any loss at large times from the
far edge of the hyperboloidal leaves.
\end{abstract}

\maketitle

\section{Introduction and statement of results}\label{sec:intro}
Near the light cone the usual wave decay of a free spinor gives
a borderline $t^{-1}$ coefficient in the high-order energy estimate
for a quadratic source in three dimensions or a cubic source in two.
For the interactions below a distinguished component of one spinor
decays faster. The issue is to control that component on both sides of
a null interface, uniformly down to zero mass and with data extending
out to spatial infinity.

We work on $\R^{1+n}$, with $n\in\{2,3\}$, Minkowski metric $\mathrm{diag}(1,-1,\ldots,-1)$, and the Dirac operator
\begin{equation}\label{eq:dirac}
\D_m=-i\gamma^\mu\partial_\mu+m,\qquad 0\le m\le1.
\end{equation}
The gamma matrices satisfy $\{\gamma^\mu,\gamma^\nu\}=2\eta^{\mu\nu}I$ with
$(\gamma^0)^\dagger=\gamma^0$ and $(\gamma^a)^\dagger=-\gamma^a$ for $1\le a\le n$.
Repeated spatial indices are summed using the Euclidean metric. Write
\begin{equation}\label{eq:clifford}
\beta=\gamma^0,\quad \alpha^a=\gamma^0\gamma^a,\quad \bpsi=\psi^\dagger\beta,
\quad \{\alpha^a,\alpha^b\}=2\delta^{ab}I,\quad\{\alpha^a,\beta\}=0.
\end{equation}
The spinor dimension is $d_2=2$ and $d_3=4$.

We study the following equations, with the two quadratic terms allowed
to act simultaneously.
\begin{equation}\label{eq:models}
\left\{\begin{aligned}
&n=3:\quad \D_m\psi=(\bpsi\psi)c_S+(\bpsi i\gamma^5\psi)c_P,
&& c_S,c_P\in\C^4\text{ fixed},\\
&n=2:\quad \D_m\psi=\lambda(\bpsi\psi)\psi,
&&\lambda\in\R\text{ fixed}.
\end{aligned}\right.
\end{equation}
In dimension three we set $\gamma^5=i\gamma^0\gamma^1\gamma^2\gamma^3$.
Since $i\beta\gamma^5$ is Hermitian, $\bar\psi i\gamma^5\psi$ is real.
The source $(\bar\psi\gamma^5\psi)c$ corresponds to $c_S=0$ and
$c_P=-ic$. Both bilinears are invariant under the proper orthochronous
Lorentz group, while the pseudoscalar changes sign under parity.
Fixed output spinors generally break Lorentz covariance of the full
quadratic equation. The cubic Soler equation is Lorentz covariant and
conserves charge for real $\lambda$. The common high-order argument
uses the transformation law of the bilinears.

We regard the fixed coefficient bound $|c_S|+|c_P|+|\lambda|\le C_{\mathrm{coeff}}$
as part of the hypotheses. All constants may depend on $C_{\mathrm{coeff}}$
but not on $m\in[0,1]$.

Define the degree and the number of lower-order factors by
\begin{equation}\label{eq:pn}
p_n=1+\frac{2}{n-1},\qquad k_n=p_n-1=\frac{2}{n-1}.
\end{equation}
Thus $(n,p_n,k_n)=(3,2,1)$ or $(2,3,2)$. These are the only degrees considered below.

Fix an initial time $t_*=2$ and write $\la z=(1+|z|^2)^{1/2}$. Given an integer $N\ge12$, impose
\begin{equation}\label{eq:data}
\mathfrak I_N(\psi_0):=\sum_{|\alpha|\le N+4}
\|\la x^{N+5}\partial_x^\alpha\psi_0\|_{L^2(\R^n)}\le\varepsilon.
\end{equation}
We prescribe $\psi(2,x)=\psi_0(x)$. We first work with $C^\infty_c$ data, keeping
the a priori constants independent of the support radius. We then take
limits in the norm \eqref{eq:data}. No support or interface condition is
imposed in the theorem. By a high-regularity solution we mean one in the class
$\psi\in C([2,\infty);H^{N+4})\cap C^1([2,\infty);H^{N+3})$.
Here and below constants may also depend on the fixed choice of gamma
matrices and on the ghost-weight parameter $\delta$, never on $m$.
The notation $\mathcal N_n(\psi)$ denotes precisely the right-hand side
of the corresponding equation in \eqref{eq:models}.

\begin{theorem}[Unified small-data global theory]\label{thm:main}
Let $n\in\{2,3\}$ and consider the corresponding equation \eqref{eq:models},
allowing both scalar and pseudoscalar terms simultaneously when $n=3$.
For any integer $N\ge12$ there exist $\varepsilon_0>0$ and $C>0$, depending
on $N$ and on the fixed nonlinear coefficients but \emph{independent of}
$m\in[0,1]$, with the following property. If \eqref{eq:data} holds with
$\varepsilon\le\varepsilon_0$, there is a unique global high-regularity
solution. For $t\ge2$ and $r=|x|$, it satisfies
\begin{align}
|\psi(t,x)|&\le \frac{C\varepsilon}{\la{t+r}^{(n-1)/2}\la{t-r}^{1/2}},\label{eq:uniform-full}\\
|P_-(x/r)\psi(t,x)|&\le C\varepsilon\la{t+r}^{-n/2},\qquad r>0,\label{eq:uniform-good}\\
m|\psi(t,x)|&\le C\varepsilon\la{t+r}^{-n/2}.\label{eq:uniform-mass}
\end{align}
Here $P_-(\omega)=\tfrac12(I-\alpha^a\omega_a)$.
The bounds \eqref{eq:uniform-full} and \eqref{eq:uniform-good}
also hold with $\psi$ replaced by any commuted field $\psi_I$ of
order $|I|\le N-3$ as defined in Section~\ref{sec:algebra}; the bound
\eqref{eq:uniform-mass} holds for $|I|\le N-4$.
In the exterior region $t-r\le1$, the stronger estimate
\begin{equation}\label{eq:uniform-good-exterior}
 |P_-(x/r)\psi_I(t,x)|\le
 C\varepsilon\la{t+r}^{-n/2}\la{1-t+r}^{-1},\qquad |I|\le N-3,\quad r>0,
\end{equation}
holds, and the ordinary exterior bound retains the localization factor
$\la{1-t+r}^{-2}$ in place of $\la{t-r}^{-1/2}$.
The mixed energy and flux functional
\eqref{eq:bootstrap-norm} satisfies $\sup_{S\ge3}\calB(S)\le C\varepsilon^2$.
In addition,
\begin{equation}\label{eq:flat-top-main}
 \sup_{t\ge2}\|\psi(t)\|_{H^N(\R^n)}\le C\varepsilon.
\end{equation}
Putting $q=N-3$ and $H_m=-i\alpha^a\partial_a+m\beta$, there exists a
unique free scattering state $\psi_{\mathrm{sc}}^{(m)}\in H^q(\R^n)$ such that
\begin{equation}\label{eq:scattering-main}
\|\psi(t)-e^{-i(t-2)H_m}\psi_{\mathrm{sc}}^{(m)}\|_{H^{N-3}(\R^n)}
\le C\varepsilon^{p_n}\la t^{-1/2}.
\end{equation}
If $m>0$ then \eqref{eq:uniform-full}--\eqref{eq:uniform-mass} also imply
\begin{equation}\label{eq:mass-min}
|\psi|\le C\varepsilon\min\!\left\{
\la{t+r}^{-(n-1)/2}\la{t-r}^{-1/2},\
 m^{-1}\la{t+r}^{-n/2}\right\}.
\end{equation}
\end{theorem}

\begin{corollary}[Dependence of the scattering state on the mass]\label{cor:mass}
Fix the dimension, coefficients and initial spinor in Theorem~\ref{thm:main}.
After decreasing $\varepsilon_0$ if necessary, for all $m,m'\in[0,1]$,
\begin{equation}\label{eq:holder}
 \|\psi_{\rm sc}^{(m)}-\psi_{\rm sc}^{(m')}\|_{H^{N-3}}
 \le C\varepsilon^{p_n}|m-m'|^{1/2}.
\end{equation}
\end{corollary}

The scattering states in \eqref{eq:holder} are normalized at $t=2$.
The common datum cancels in their difference. Section~\ref{sec:variation}
first gives an elementary exponent $1/3$ and then obtains $1/2$
by exploiting the projection in the source difference.

\subsection{Relation to previous results and contribution}\label{rem:scope}
The models considered here belong to the classical family of nonlinear Dirac
models introduced by Soler and Thirring \cite{Soler1970,Thirring1958}.  At low
regularity, endpoint Strichartz and restriction methods give critical or
near-critical well-posedness for cubic equations in two and three dimensions,
including the works of Machihara--Nakamura--Nakanishi--Ozawa,
Bejenaru--Herr, Bournaveas--Candy, and Pecher
\cite{Machihara2005,BejenaruHerr3D,BH2016,BC2016,Pecher2014}.  The Dirac--Klein--Gordon literature also identifies null structures that are
invisible in the component equations \cite{AFS2007}.  These results operate in
function spaces adapted to dispersive estimates and are complementary to the
high-regularity physical-space estimates proved below.

For quadratic Dirac equations, Tzvetkov proved a small-data massless theory in
three dimensions and formulated the special scalar and pseudoscalar channels
that later appeared in the vector-field approach \cite{Tzvetkov1998}.  Katayama
and Kubo and Li--Zang developed null-structure methods for these channels
\cite{KatayamaKubo2014,LiZang2021,LiZangVector2021}.  Zhang's theorem gives
massless compactly supported results in two and three dimensions, a massless
noncompact result in three dimensions, and a uniform-in-mass compactly
supported result in three dimensions \cite{ZhangQuadratic2023}. The latter
also applies to the pseudoscalar channel, as noted in that work; the
separate treatment of that channel is therefore not a novelty claim here.
Dong--Li \cite{DongLi2022}
proved the uniform-in-mass global theory, unified decay and scattering for the
cubic Soler equation in two dimensions with compactly supported data.  Zhang subsequently removed compact support for general
cubic nonlinearities in the massless two-dimensional problem and obtained
scattering with a logarithmic loss in the explicit rate
\cite{ZhangCubic2024}. Candy--Herr \cite{CandyHerr} establish uniform
critical-space scattering for Lorentz-covariant cubic Dirac equations and
convergence of scattering states and wave operators in the massless and
nonrelativistic limits by a different, Fourier-analytic method.
Related first-order spinorial current methods are also developed for
general nonlinearities by Yang--Zang \cite{YangZang2026}.
For coupled systems, hyperboloidal currents and
noncompact-data estimates were developed by Dong--LeFloch--Wyatt, Dong--Wyatt,
and Dong--Li--Ma--Yuan \cite{DongLeFlochWyatt2021,DongWyatt2022,DongLiMaYuan2024},
and the geometric split used here is closest in spirit to Zhang's
Dirac--Klein--Gordon analysis \cite{ZhangDKG2024}.

Our result is deliberately high-regularity, and we make no claim of a
critical-space improvement. Nor do we claim that massless-limit convergence
of scattering states for cubic Dirac equations is new. The contribution is
instead the following combination of conclusions and estimates in one
physical-space argument.
\begin{itemize}
\item The mass-uniform pointwise theory for the stated quadratic and cubic
channels extends to polynomially localized data without compact support.
The scalar and pseudoscalar quadratic channels can coexist with arbitrary
fixed output spinors. Their common commuted null algebra does not require
Lorentz covariance of the full quadratic equation.
\item The interior and exterior positive Dirac currents glue exactly at
$u=1$ without requiring a zero trace. Control of the whole weighted cone
family, rather than just of the interface flux, yields a boundary-uniform
pointwise estimate for the incoming characteristic component, with at most
three extra commutations and with the exterior localization in
\eqref{eq:uniform-good-exterior}.
\item The absolute commuted current bound also controls complete flat
slices through order $N$. It leads to the quantitative scattering remainder
in $H^{N-3}$ and, by a two-level difference argument, to the explicit
nonlinear-order H\"older modulus \eqref{eq:holder} between any two masses.
\end{itemize}
The weighted high-regularity assumption \eqref{eq:data} is stronger than
those used in critical theory. Our emphasis is the simultaneous control of
pointwise decay, the full outgoing-cone family and a quantitative mass modulus,
not the optimal data topology or the optimality of the $1/2$ exponent.

Table~\ref{tab:prior} records the hypotheses and conclusions that are directly
comparable.  The index $j$ is local to each cited theorem, and the decay
expressions are written only at the level of their displayed leading powers.

\begin{table}[htbp]
\caption{Selected small-data results and the present theorem.}
\label{tab:prior}
\small
\setlength{\tabcolsep}{4pt}
\renewcommand{\arraystretch}{1.12}
\begin{tabularx}{\linewidth}{@{}P{.225\linewidth}P{.315\linewidth}Y@{}}
\toprule
Equation and work & Mass and data & Conclusions \\
\midrule
Zhang \cite[Thm.~1.3]{ZhangQuadratic2023}, 3D quadratic &
$m=0$, $t_0=0$, $j\ge3$, with $\la x^{k+1}\nabla^k\psi_0$ small in $L^2$ for $k\le j$. &
Linear scattering and decay $\la{t+r}^{-1}\la{t-r}^{-3/2}$. \\
\addlinespace
Zhang \cite[Thm.~1.4]{ZhangQuadratic2023}, 3D quadratic &
$0\le m\le1$, unit-ball support at $t=2$, small $H^j$ data, $j\ge3$. &
Uniform global existence, scattering (also for the pseudoscalar channel), and decay of size $\varepsilon/(t\sqrt{t-r}+mt^{3/2})$. \\
\addlinespace
Dong--Li \cite[Thms.~1.1, 1.3]{DongLi2022}, 2D Soler &
$0\le m\le1$, unit-ball support at $t=2$, small $H^{j+1}$ data, $j\ge2$. &
Uniform decay $\varepsilon/(\sqrt{t(t-r)}+mt)$ and an $H^{j+1}$ scattering error $O(t^{-1/2})$. \\
\addlinespace
Zhang \cite[Thms.~1.1, 1.2]{ZhangCubic2024}, 2D cubic &
$m=0$, weighted $L^1$ and $L^2$ data without support restriction. &
General cubic nonlinearities have sharp decay; for the Soler channel the $H^j$ scattering rate is $O(t^{-1/2}\log(2+t))$. \\
\addlinespace
Candy--Herr \cite{CandyHerr}, cubic Dirac &
$m\in\mathbb R$, small data in mass-dependent critical spaces, without spatial weights. &
Critical scattering and convergence results in the massless and nonrelativistic limits. \\
\addlinespace
Theorem~\ref{thm:main} and Corollary~\ref{cor:mass} &
$0\le m\le1$, weighted data \eqref{eq:data}, no support restriction. &
Both 3D quadratic channels may coexist. Uniform $H^N$ control, commuted pointwise decay, an $H^{N-3}$ scattering error $O(\varepsilon^{p_n}t^{-1/2})$, and the two-mass modulus \eqref{eq:holder}. \\
\bottomrule
\end{tabularx}
\end{table}

The comparison is at different regularity levels. In particular, the present
result does not improve the critical theories, while it combines noncompact weighted data, uniform-in-mass pointwise
estimates and a quantitative two-mass modulus in one physical-space framework.
\subsection{Proof strategy}
On a finite mixed domain we estimate the ordinary components on
spacelike slices and the exterior good component on outgoing cones.
The flux on the interface alone would only give a trace at $t-r=1$.
When the projected factor carries few derivatives, its pointwise
bound supplies an integrable coefficient. At top order the positive
spacetime term in the weighted identity absorbs it. The identity
$k_n(n-1)=2$ gives the same exterior time powers in the two dimensions.

We continue smooth compactly supported solutions across finite mixed
leaves in Section~\ref{sec:bootstrap}. Once complete time slices are
available, a weighted estimate at order $N+4$ gives convergence for
general data. Section~\ref{sec:scattering} first establishes the uniform flat-slice
bound at order $N$ directly from the absolute current integrals, then
proves mass-weighted decay and scattering at order $q=N-3$. Finally,
Appendix~\ref{app:mass} uses the already established flat-slice and pointwise
bounds to estimate differences, first at order $q$ and then at order $N$.
No scattering estimate is used to close the global mixed bootstrap. The
spectral calculation in Section~\ref{sec:comparison} is independent
of this proof.

\section{Spinorial commutators and common null algebra}\label{sec:algebra}
For the vector-field approach to spinorial null structure and decay,
see Li and Zang \cite{LiZang2021,LiZangVector2021}; the frequency-localized
pseudoscalar cancellation is discussed by Li \cite{LiDivCurl2026}.
We record the conventions needed for both dimensions and for the two
fixed output spinors. Let
\begin{equation}\label{eq:fields}
\widehat L_a=t\partial_a+x_a\partial_t-\frac12\alpha^a,
\qquad\widehat\Omega_{ab}=x_a\partial_b-x_b\partial_a+\frac12\alpha^a\alpha^b\quad(a<b),
\end{equation}
and denote by $\widehat\Z$ the family of these fields and all translations
$\partial_\mu$. Direct Clifford-algebra calculations give
\begin{equation}\label{eq:commute}
[\D_m,\widehat Z]=0\qquad(\widehat Z\in\widehat\Z).
\end{equation}
We use sums over \emph{ordered words} $I$ in this family. For $\psi_I=\widehat Z^I\psi$,
\begin{equation}\label{eq:commuted}
\D_m\psi_I=F_I:=\widehat Z^I\op(\psi).
\end{equation}
To verify the signs in \eqref{eq:commute}, let $D=\gamma^\mu\partial_\mu$
and let $L_a,\Omega_{ab}$ be the differential parts of \eqref{eq:fields}.
Then $[D,L_a]=\gamma^0\partial_a+\gamma^a\partial_t$ and
$[D,\Omega_{ab}]=\gamma^a\partial_b-\gamma^b\partial_a$. The identity
$[\gamma^\mu,\gamma^\nu\gamma^\lambda]
=2\eta^{\mu\nu}\gamma^\lambda-2\eta^{\mu\lambda}\gamma^\nu$
gives, for a spatial index $c$,
\[
\begin{aligned}
 [\gamma^0,-\alpha^a/2]&=-\gamma^a,&
 [\gamma^c,-\alpha^a/2]&=-\delta_{ca}\gamma^0,\\
 [\gamma^0,\alpha^a\alpha^b/2]&=0,&
 [\gamma^c,\alpha^a\alpha^b/2]&=\delta_{ca}\gamma^b-\delta_{cb}\gamma^a .
\end{aligned}
\]
Thus the spin matrices cancel both differential commutators.
The scalar mass commutes with every generator.
All constants may depend on $N$ and the finite family of generators.
Projector bounds are stated for $r>0$. Values of $P_\pm$ at the
origin may be chosen arbitrarily in integrals. The smooth matrix $A$ introduced below
is used for all interior differentiations.

For $r>0$, define $\omega=x/r$, $\alpha^r=\alpha\cdot\omega$, and the orthogonal projectors
\begin{equation}\label{eq:Ppm}
P_\pm(\omega)=\frac12(I\pm\alpha^r),\qquad \psi_{I,\pm}=P_\pm\psi_I.
\end{equation}
For any spinor $\phi$ write $\phi_\pm=P_\pm\phi$.
Since $\{\beta,\alpha^r\}=0$, $P_\pm\beta P_\pm=0$ and
\begin{equation}\label{eq:null-bilinear}
\bar\phi\chi=\phi_+^\dagger\beta\chi_-+\phi_-^\dagger\beta\chi_+,\qquad
|\bar\phi\chi|\le |\phi_-||\chi|+|\phi||\chi_-|.
\end{equation}

\begin{lemma}[Commutation-stable nonlinear null structure]\label{lem:null}
For either nonlinearity in \eqref{eq:models}, at every point with $r>0$,
\begin{equation}\label{eq:null-high}
|F_I|\le C_N\sum_{\substack{|J_1|+\cdots+|J_{p_n}|\le |I|}}
\sum_{\ell\in\{1,2\}}
|\psi_{J_\ell,-}|\prod_{q\ne\ell}|\psi_{J_q}|.
\end{equation}
Here $J_1,J_2$ index the inputs of the Dirac-adjoint bilinear $\bar\psi\Gamma\psi$,
where $\Gamma\in\{I,i\gamma^5\}$ for $n=3$ and $\Gamma=I$ for $n=2$. The
cubic term has one further spinor factor.
\end{lemma}
\begin{proof}
Write $\widehat Z=Z+\Sigma_Z$. The constant spin matrices in \eqref{eq:fields} obey
$\Sigma_Z^\dagger\beta+\beta\Sigma_Z=0$. The pseudoscalar matrix $\gamma^5$
exists in the four-component representation used in dimension three and
commutes with every proper-Lorentz spin generator, so
\begin{equation}\label{eq:gamma5-spin}
[\gamma^5,\Sigma_Z]=0\quad(n=3),\qquad
\Sigma_Z^\dagger\beta\Gamma+\beta\Gamma\Sigma_Z=0
\quad\text{for each admissible }\Gamma.
\end{equation}
Here $\Gamma=I$ in either dimension, with $\Gamma=i\gamma^5$ also
allowed in dimension three. In that dimension $\gamma^5$ commutes
with every $\alpha^a$, whereas $\beta$ anticommutes with each $\alpha^a$
in both dimensions. Consequently
\begin{equation}\label{eq:null-unified-gamma}
\{\beta\Gamma,\alpha^r\}=0,
\quad P_\pm\beta\Gamma P_\pm=0,
\quad
|\bar\phi\Gamma\chi|\le C_\Gamma\big(|\phi_-||\chi|+|\phi||\chi_-|\big).
\end{equation}
For every admissible channel, \eqref{eq:gamma5-spin} gives
\begin{equation}\label{eq:spin-leibniz}
Z(\bar\phi\Gamma\chi)=\overline{\widehat Z\phi}\,\Gamma\chi+\bar\phi\,\Gamma\widehat Z\chi.
\end{equation}
In dimension two,
$\widehat Z((\bpsi\psi)\psi)=Z(\bpsi\psi)\psi+(\bpsi\psi)\widehat Z\psi$.
Repeated application of \eqref{eq:spin-leibniz} gives terms $(\overline{\psi_J}\psi_K)\psi_L$.
In dimension three write $c_I=c_S$ for the identity channel and
$c_{i\gamma^5}=c_P$. Then
\begin{equation}\label{eq:commute-mixed}
\widehat Z\big[(\bar\psi\psi)c_S+(\bar\psi i\gamma^5\psi)c_P\big]
=\sum_{\Gamma\in\{I,i\gamma^5\}}
\big[(\overline{\widehat Z\psi}\,\Gamma\psi+\bar\psi\Gamma\widehat Z\psi)c_\Gamma
+(\bar\psi\Gamma\psi)\Sigma_Zc_\Gamma\big].
\end{equation}
For a word of length $d$ assign each of its $d$ positions to one
of three slots, preserving order within each slot. In the cubic case
the slots are the two bilinear inputs and the last spinor. In the
quadratic case the third slot acts on $c_\Gamma$ by the ordered
product of its spin matrices (zero for a translation in that slot).
Induction using \eqref{eq:spin-leibniz} gives a sum over these $3^d$
assignments per channel, with multiplicities retained. In particular,
the order on the spinor fields totals at most $d$. Applying
\eqref{eq:null-unified-gamma} proves \eqref{eq:null-high}.

We will also use the difference version of this expansion. For any
of the resulting products $\mathcal T$ of $p=p_n$ spinor inputs,
including conjugate-linear slots,
\begin{equation}\label{eq:telescoping}
 \mathcal T(f_1,\ldots,f_p)-\mathcal T(g_1,\ldots,g_p)
 =\sum_{j=1}^p\mathcal T(g_1,\ldots,g_{j-1},f_j-g_j,f_{j+1},\ldots,f_p).
\end{equation}
The projection still falls on one of the two bilinear inputs, which
may itself be the difference. This follows by applying the bilinear
identity after telescoping.
\end{proof}

\begin{remark}
In the cubic equation ($n=2$), the coupling $\lambda\in\R$ implies $\partial_\mu(\bpsi\gamma^\mu\psi)=0$
at zero order. In addition, the energy pairing with the term $\lambda(\bpsi\psi)\psi_I$
is purely real and disappears from the current source. The bootstrap works
without these cancellations. See
\eqref{eq:charge-2d} for the charge identity and
Section~\ref{sec:charge} for the comparison with quadratic interactions.
\end{remark}

\section{Mixed foliations, energies, and exact interface cancellation}\label{sec:geometry}
Set
\begin{equation}\label{eq:uv}
u=t-r,\quad v=t+r,\quad s=(t^2-r^2)^{1/2}\quad\text{where }t>r.
\end{equation}
Fix the outgoing interface $\mathcal C_*=\{u=1\}$ and let
\begin{equation}\label{eq:inner-outer}
\intint=\{u\ge1\},\qquad \ext=\{u\le1\}.
\end{equation}
For $s\ge s_0=3$, define the interior truncated hyperboloid
\begin{equation}\label{eq:H}
\mathcal H_s^{\rm int}=\{t^2-r^2=s^2,\ u\ge1\}.
\end{equation}
The interface intersection occurs at
\begin{equation}\label{eq:T_s}
T_s=\frac{s^2+1}{2},\qquad R_s=\frac{s^2-1}{2}.
\end{equation}
The exterior part of the mixed slice is $\mathcal P_s^{\rm ext}=\{t=T_s,\ r\ge R_s\}$, so
\begin{equation}\label{eq:Sigma}
\Sigma_s=\mathcal H_s^{\rm int}\cup\mathcal P_s^{\rm ext}.
\end{equation}
Write $T_0=T_{s_0}=5$. The original Cauchy slice $t=2$ is propagated to $\Sigma_{s_0}$ in the finite time slab $2\le t\le5$.

For clarity, the graph of $\Sigma_S$ and the spacetime on which a
bootstrap with terminal parameter $S$ is made are
\begin{align}
 g_S(x)&=\min\{\sqrt{S^2+|x|^2},T_S\},\label{eq:mixed-graph}\\
 \mathcal D_S&=\{(t,x):2\le t\le g_S(x)\}.\label{eq:mixed-domain}
\end{align}
In particular, $\mathcal D_S$ contains the full flat slab $2\le t\le S$,
but generally does not contain the full slice $t=T_S$.
The parts not covered by the interior leaves $3\le s\le S$ or the
exterior slices $5\le t\le T_S$ lie in $2\le t\le5$.
The graphs are uniformly spacelike on bounded parameter intervals,
as follows from
\begin{equation}\label{eq:finite-spacelike}
 |\nabla g_S|\le\frac{R_S}{T_S}=\frac{S^2-1}{S^2+1}<1
 \quad\hbox{almost everywhere}.
\end{equation}
Stokes' theorem applies to the two smooth pieces meeting at $u=1$.
No boundary data are prescribed there.

\subsection{The hyperboloidal charge}
For earlier hyperboloidal Dirac energy estimates, see
\cite{DongLeFlochWyatt2021,DongLi2022,ZhangDKG2024}.
As in \cite{ZhangDKG2024}, we keep the flux
through the lateral boundary of each cap.
Let
\begin{equation}\label{eq:hA}
h=\frac st,\qquad A=I-\frac{x_a}{t}\alpha^a.
\end{equation}
Define, using the flat $x$-parametrization of the hyperboloid,
\begin{equation}\label{eq:EH}
\Eh(s)=\sum_{|I|\le N}\int_{\mathcal H_s^{\rm int}}\psi_I^\dagger A\psi_I\dd x.
\end{equation}
The identity $A^2-2A=-h^2 I$ yields the exact positive decomposition
\begin{equation}\label{eq:coercive}
\Eh(s)=\frac12\sum_{|I|\le N}\big(\|A\psi_I\|_{L_f^2}^2+\|h\psi_I\|_{L_f^2}^2\big).
\end{equation}
Since $A=(1-r/t)P_++(1+r/t)P_-$,
\begin{equation}\label{eq:goodL2}
\sum_{|I|\le N}\big(\|h\psi_I\|_2^2+\|\psi_{I,-}\|_2^2\big)\le C\Eh(s).
\end{equation}
Here $L_f^2$ and the unqualified slice norms in \eqref{eq:goodL2}
use $\dd x$. Indeed the induced area $h\dd x$ cancels the factor
$h^{-1}$ in the unit conormal $h^{-1}(1,-x/t)$.

\subsection{The exterior ghost weight and flux}
Choose $0<\delta<1/4$, $b=2$, and for $u\le1$ define
\begin{equation}\label{eq:weight}
\chi_\delta(u)=\int_u^1\la z^{-1-2\delta}\dd z,
\qquad w(u)=e^{\chi_\delta(u)}\la{1-u}^{2b}.
\end{equation}
Since the integrand defining $\chi_\delta$ is integrable at $-\infty$ and
\[
 \frac{w'}w=-\la u^{-1-2\delta}-\frac{2b(1-u)}{1+(1-u)^2},
\]
we have
\begin{equation}\label{eq:wprops}
w(1)=1,\quad w'(u)<0,\quad
w(u)\simeq\la{1-u}^{2b},\quad
\frac{w}{-w'}\le C\la u,\quad
\left|\frac{w'}w\right|\le C.
\end{equation}
For $0\le1-u\le1$ the first term of $-w'/w$ is bounded below.
For $1-u\ge1$ the polynomial factor contributes at least $b/(1-u)$.
These two bounds give the ratio in \eqref{eq:wprops}, including at
the interface.
Extend $w$ by the continuous, locally Lipschitz weight
\begin{equation}\label{eq:rho}
 \rho(u)=\begin{cases}w(u),&u\le1,\\1,&u\ge1.\end{cases}
\end{equation}
In particular $\rho\ge1$ and $-\rho'\ge0$ almost everywhere.
Let
\begin{align}
\Ee(t)&=\sum_{|I|\le N}\int_{r\ge t-1}w(t-r)|\psi_I(t,x)|^2\dd x,\label{eq:Eext}\\
\GN(T)&=2\sum_{|I|\le N}\int_{T_0}^T\int_{r\ge t-1}(-w'(u))|\psi_{I,-}|^2\dd x\dd t.\label{eq:ghost}
\end{align}
For $a\le1$, a truncated outgoing cone has $v_0(a)=2T_0-a$ and $v_T(a)=2T-a$. Define
\begin{equation}\label{eq:flux}
\Fn^T(a)=\sum_{|I|\le N}\int_{v_0(a)}^{v_T(a)}\int_{S^{n-1}}
r^{n-1}|P_-\psi_I|^2\dd\omega\dd v,
\quad r=\frac{v-a}{2}.
\end{equation}
Here $\psi_I$ is evaluated at $((v+a)/2,(v-a)\omega/2)$.
The surface densities are $r\dd v\dd\theta$ for $n=2$ and
$r^2\dd v\dd\omega$ for $n=3$.

\subsection{Stokes identities}
For any commuted field satisfying \eqref{eq:commuted}, let
\begin{equation}\label{eq:current}
J_I^\mu=\overline{\psi_I}\gamma^\mu\psi_I,\qquad
S_I=-2\operatorname{Im}(\overline{\psi_I}F_I).
\end{equation}
Pairing the equation and its adjoint gives
$2\operatorname{Re}(i\psi_I^\dagger\beta F_I)
=-2\operatorname{Im}(\overline{\psi_I}F_I)$, hence
\begin{equation}\label{eq:divergence}
\partial_\mu J_I^\mu=S_I.
\end{equation}
The mass term cancels exactly. Since $J_I^\mu\partial_\mu u=2|\psi_{I,-}|^2$,
\begin{equation}\label{eq:wdiv}
\partial_\mu(wJ_I^\mu)+2(-w')|\psi_{I,-}|^2=wS_I.
\end{equation}
On $u=a$, the density on the outgoing boundary of $\{u\le a\}$
is $2r^{n-1}|\psi_{I,-}|^2\dd t\dd\omega$. Since $v=2t-a$,
this is exactly $r^{n-1}|\psi_{I,-}|^2\dd v\dd\omega$ as in
\eqref{eq:flux}.

\begin{proposition}[Exact mixed-current identity]\label{prop:gluing}
Let $\psi$ be a smooth solution on $\mathcal D_S$ with compactly
supported initial data. For $s_0\le s\le S$ and $T_s$ as in
\eqref{eq:T_s}, we have
\begin{align}
\Eh(s)+\Ee(T_s)+\GN(T_s)
&=\Eh(s_0)+\Ee(T_0)+\mathcal S_N^{\rm int}[s_0,s]
+\mathcal S_N^{\rm ext}[T_0,T_s],\label{eq:glue}\\
\mathcal S_N^{\rm int}[s_0,s]
&:=\sum_{|I|\le N}\int_{s_0}^s\int_{\mathcal H_\tau^{\rm int}}
\frac\tau t S_I\dd x\dd\tau,\label{eq:Sint}\\
\mathcal S_N^{\rm ext}[T_0,T]
&:=\sum_{|I|\le N}\int_{T_0}^T\int_{r\ge t-1}w(u)S_I\dd x\dd t.\label{eq:Sext}
\end{align}
For each $a\le1$, write $E^{\rm ext}_{N,a}(t)$ and $G_{N,a}(T)$
for \eqref{eq:Eext} and \eqref{eq:ghost} with $r\ge t-1$ replaced by
$r\ge t-a$, and restrict the source in the same way.
For $T_0\le T\le T_S$ the exterior identity on $u\le a$ reads
\begin{equation}\label{eq:cone-stokes}
E^{\rm ext}_{N,a}(T)+w(a)\Fn^T(a)+G_{N,a}(T)
=E^{\rm ext}_{N,a}(T_0)+\mathcal S^{\rm ext}_{N,a}[T_0,T].
\end{equation}
\end{proposition}
\begin{proof}
The Jacobian in the interior is $\dd t\dd x=(s/t)\dd s\dd x$.
The outward conormal on the lateral face of the interior points
toward decreasing $u$. Integrating \eqref{eq:divergence} and
\eqref{eq:wdiv} on the two sides separately gives
\begin{align*}
 \Eh(s)-\Eh(s_0)-\Fn^{T_s}(1)&=\mathcal S_N^{\rm int}[s_0,s],\\
 \Ee(T_s)-\Ee(T_0)+w(1)\Fn^{T_s}(1)+\GN(T_s)
 &=\mathcal S_N^{\rm ext}[T_0,T_s].
\end{align*}
The traces agree, and $w(1)=1$ cancels the two fluxes on addition.
Restricting the exterior calculation to $u\le a$ gives
\eqref{eq:cone-stokes} with its positive outgoing flux.
For compactly supported data, finite propagation
(Section~\ref{sec:local}) makes the outer boundary term zero on every
finite truncated domain once its radius is sufficiently large.
Alternatively, a cutoff equal to one on $r\le R$ and zero on $r\ge2R$
costs at most
\[
 \frac{C}{R}\int_{T_0}^{T}\int_{\{R\le r\le2R,\ u\le a\}}
 w|\psi_I|^2\dd x\dd t .
\]
This tends to zero whenever the exterior energy is locally integrable
in time. The proof for general data below passes the positive bounds
to the limit directly.
\end{proof}

\section{Unified pointwise estimates from the mixed energies}\label{sec:sobolev}
Throughout this section the solution is assumed to exist on
$\mathcal D_S$. We take $3\le s\le S$ on the interior leaves and
$5\le T\le T_S$ for every exterior terminal time. The estimates
are conditional on the indicated energies and independent of $m$.

\begin{lemma}[Truncated hyperboloidal Sobolev]\label{lem:Hsob}
For $n=2$ or $3$, $s\ge s_0=3$, and each sufficiently smooth spinor $f$ on $\mathcal H_s^{\rm int}$,
\begin{equation}\label{eq:Hsob}
\sup_{\mathcal H_s^{\rm int}}t^{n/2}|f(t,x)|
\le C\sum_{|J|\le2}\|L^Jf\|_{L_f^2(\mathcal H_s^{\rm int})},
\end{equation}
where $L_a=t\partial_a+x_a\partial_t$. No vanishing boundary condition at $u=1$ is assumed.
\end{lemma}
\begin{proof}
On the graph $t=t_s(x)=\sqrt{s^2+|x|^2}$, a spatial derivative
of the pullback equals $t^{-1}L_a$ applied before restriction.
At $x_0$ use a ball of radius $2^{-8}t_s(x_0)$. The ratio
$R_s/t_s(x_0)\ge4/5$ ensures a uniform $H^2$ extension across the
spherical boundary on that scale. Lemma~\ref{lem:cap-ext} constructs
this extension and Proposition~\ref{prop:H-uniform-detail} proves the
rescaled estimate, including both graph derivatives.
\end{proof}

\begin{lemma}[Interior ordinary and good-component decay]\label{lem:interior-decay}
For $|I|\le N-3$ and $(t,x)\in\mathcal H_s^{\rm int}$ on an existing
leaf $s_0\le s\le S$ (with $r>0$ for the projected estimate),
\begin{equation}\label{eq:interior-decay}
|\psi_I(t,x)|\le C\Eh(s)^{1/2}\frac{t^{1-n/2}}s,
\qquad
|\psi_{I,-}(t,x)|\le C\Eh(s)^{1/2}t^{-n/2}.
\end{equation}
The full matrix estimate, valid also at $r=0$, is
\begin{equation}\label{eq:A-decay}
 |A\psi_I(t,x)|\le C\Eh(s)^{1/2}t^{-n/2}.
\end{equation}
\end{lemma}
\begin{proof}
Put $h=s/t$. Since $L_ah=-(x_a/t)h$ and $L_a(x_b/t)$ is bounded,
$\sum_{|J|\le2}|L^J(h\psi_I)|\le Ch\sum_{|K|\le|I|+2}|\psi_K|$. Applying
\eqref{eq:Hsob} and \eqref{eq:coercive} to $f=h\psi_I$ gives the first
estimate.

For the second estimate, one needs the exact matrix commutator
\begin{equation}\label{eq:good-commutator}
\widehat L_a(A\phi)=A\widehat L_a\phi-(\alpha^a+x_a/t)A\phi.
\end{equation}
Indeed, with $y=x/t$ one has
$L_ay_b=\delta_{ab}-y_ay_b$ and
$[-\alpha^a/2,A]=\alpha^a(\alpha\cdot y)-y_a I$.
Adding these contributions gives
$[\widehat L_a,A]=-(\alpha^a+y_aI)A$, with $A$ on the right.
Put $B_a=-\alpha^a/2-y_aI$. The ordinary derivative satisfies
$L_a(A\phi)=A\widehat L_a\phi+B_aA\phi$. Applying $L_b$ gives
\[
\begin{aligned}
 L_b L_a(A\phi)
   &=A\widehat L_b\widehat L_a\phi+B_b A\widehat L_a\phi
     +B_a A\widehat L_b\phi\\
   &\quad+\big(B_aB_b-(\delta_{ab}-y_ay_b)I\big)A\phi .
\end{aligned}
\]
In particular, the order is $B_aB_b$ and every coefficient acts
on the left of $A$. Since $|y|\le1$,
\[
 \sum_{|J|\le2}|L^J(A\psi_I)|
 \le C\sum_{|K|\le |I|+2}|A\psi_K|.
\]
Equations \eqref{eq:Hsob} and \eqref{eq:coercive}
now give \eqref{eq:A-decay}. At $r>0$,
$P_-A=(1+r/t)P_-$ gives the projected estimate in
\eqref{eq:interior-decay}.
\end{proof}

\begin{lemma}[Exterior constant-time Sobolev]\label{lem:flat}
On the existing exterior slices $T_0\le t\le T\le T_S$, for $u=t-r\le1$ and $|I|\le N-3$,
\begin{equation}\label{eq:flat-sob}
|\psi_I(t,r\omega)|\le \frac{C\Ee(t)^{1/2}}{r^{(n-1)/2}\sqrt{w(u)}}
\le\frac{C\Ee(t)^{1/2}}{v^{(n-1)/2}\la{1-u}^{b}}.
\end{equation}
\end{lemma}
\begin{proof}
Use Lemma~\ref{lem:flat-detail} with $\phi=\psi_I$. A radial
derivative and $\ell=n-1$ rotations cost at most three commuting
fields. Since $|I|+\ell+1\le N$, the resulting norms are bounded
by $C\Ee(t)^{1/2}$. Now $r\simeq v$ and \eqref{eq:wprops} give
the second bound.
\end{proof}

\begin{lemma}[Weighted outgoing-cone trace]\label{lem:cone}
Suppose
\begin{equation}\label{eq:cone-bootstrap}
\sup_{a\le1}w(a)\Fn^T(a)\le M^2,
\qquad\sup_{T_0\le t\le T}\Ee(t)\le M^2.
\end{equation}
Then for all $u\le1$, $T_0\le t\le T$, and $|I|\le N-3$,
\begin{equation}\label{eq:cone-pointwise}
|P_-\psi_I(t,x)|\le CMv^{-n/2}\la{1-u}^{-1}.
\end{equation}
\end{lemma}
\begin{proof}
Fix $a=u$. Two identities explain why the flux controls the
derivatives required in the trace. With $L_r=\omega^aL_a$ and
$\widehat L_r=L_r-\alpha^r/2$, they read
\begin{align}
 [\widehat\Omega_{ab},P_-]&=0,\label{eq:Pomega-comm}\\
 v\partial_v(P_-\psi_I)&=P_-\widehat L_r\psi_I+
 uP_-\partial_u\psi_I-\tfrac12P_-\psi_I.\label{eq:null-generator}
\end{align}
For $v\ge2v_0(a)$, the past segment $[v/2,v]$ lies on the known
part of that cone. Lemma~\ref{lem:cone-detail} gives
\begin{equation}\label{eq:trace-intermediate}
 |P_-\psi_I(a,v,\omega)|\le
 \frac{C(1+|a|)\Fn^T(a)^{1/2}}{r^{(n-1)/2}v^{1/2}} .
\end{equation}
Here $(1+|a|)/\sqrt{w(a)}\le C\la{1-a}^{-1}$ because $b=2$.
At the initial end $v<2v_0(a)$, use $v\le C\la{1-a}$ and
\eqref{eq:flat-sob} at the current time; in fact
$v^{-\kappa}\la{1-a}^{-2}\le C v^{-n/2}\la{1-a}^{-1}$,
where $\kappa=(n-1)/2$. Both estimates give \eqref{eq:cone-pointwise}.
Appendix~\ref{app:cone-trace} proves the identities and the
differentiated bounds without an endpoint vanishing assumption.
\end{proof}

Define the mixed bootstrap norm
\begin{equation}\label{eq:bootstrap-norm}
\calB(S):=\sup_{s_0\le s\le S}\Eh(s)
+\sup_{T_0\le t\le T_S}\Ee(t)
+\GN(T_S)+\sup_{a\le1}w(a)\Fn^{T_S}(a).
\end{equation}
The preceding estimates combine on the set
\begin{equation}\label{eq:decay-domain}
 \mathcal R_S=
 \{u\ge1,\ 3\le s\le S\}\ \cup\
 \{u\le1,\ 5\le t\le T_S\}.
\end{equation}
If $\calB(S)^{1/2}\le M$, then on $\mathcal R_S$ we have
\begin{equation}\label{eq:all-decays}
|\psi_I(t,x)|\le \frac{CM}{\la v^{(n-1)/2}\la u^{1/2}},
\qquad
|\psi_{I,-}(t,x)|\le CM\la v^{-n/2},\qquad |I|\le N-3.
\end{equation}
The projected bound is understood for $r>0$. Indeed, in the
interior $s^2=uv$, $t\simeq v$ and $u\ge1$, whereas in the exterior
$\la{1-u}\simeq\la u$. On $\mathcal D_S\setminus\mathcal R_S$
we use the separate initial-slab estimate \eqref{eq:slab-pointwise} below.
On the interior part of $\mathcal R_S$ the more precise ordinary
estimate is $CM a_n(t,s)$ with
\begin{equation}\label{eq:a_n}
a_n(t,s)=\frac{t^{1-n/2}}s\le s^{-n/2}.
\end{equation}
On the exterior part of $\mathcal R_S$, the corresponding estimate is $CMv^{-(n-1)/2}\la{1-u}^{-b}$.
The exterior projected estimate also retains $\la{1-u}^{-1}$ as in
\eqref{eq:cone-pointwise}. The spatial weight is useful in the cone trace.
For the exterior current estimate itself, the weaker ordinary bound
in \eqref{eq:all-decays} suffices.

\section{A common nonlinear error bound}\label{sec:nonlinear}
We use three identities for the two integer degrees,
\begin{equation}\label{eq:key-counts}
k_n\frac n2=\frac n{n-1}>1,
\qquad\frac n2+(k_n-1)\frac{n-1}{2}=\frac32,
\qquad k_n\frac{n-1}{2}=1.
\end{equation}
In a monomial on the right of \eqref{eq:null-high}, choose a factor
$\psi_H$ of maximal derivative order, breaking ties arbitrarily.
All other $k_n$ factors have order at most
$\lfloor |I|/2\rfloor\le N-4$ for $|I|\le N$ and $N\ge12$.
They therefore satisfy \eqref{eq:all-decays}. The distinguished
projection acts either on $\psi_H$ or on one of these lower-order
factors.
\begin{proposition}[Unified nonlinear current estimates]\label{prop:nonlinear}
Suppose $\calB(S)^{1/2}\le M$ on the existing domain $\mathcal D_S$.
For every $\eta>0$ the integrated current sources in
Proposition~\ref{prop:gluing} satisfy
\begin{align}
|\mathcal S_N^{\rm int}[s_0,S]|
&\le CM^{k_n}\int_{s_0}^S s^{-n/(n-1)}\Eh(s)\dd s,\label{eq:NL-int}\\
|\mathcal S_N^{\rm ext}[T_0,T_S]|
&\le\eta\GN(T_S)
+C_\eta M^{k_n}\int_{T_0}^{T_S}t^{-3/2}\Ee(t)\dd t
+C_\eta M^{2k_n}\int_{T_0}^{T_S}t^{-2}\Ee(t)\dd t.\label{eq:NL-ext}
\end{align}
The latter inequality also holds on each subregion $u\le a\le1$, with $\Ee,\GN$
restricted to that subregion and constants uniform in $a$.
In fact the same right-hand sides bound the integrals with $S_I$ replaced
by $|S_I|$. This absolute bound will also control the flat-slice
energies in Proposition~\ref{prop:flat-top} and the difference estimates
in Appendix~\ref{app:mass}.
\end{proposition}
\begin{proof}
Write $h=s/t$. In the interior first suppose the high-order factor is good.
After taking the $k_n$ low-order factors in $L^\infty$, \eqref{eq:goodL2}
gives
\begin{align*}
\int_{\mathcal H_s^{\rm int}}
h|\psi_I||\psi_{H,-}|\prod_{q=1}^{k_n}|\psi_{L_q}|\dd x
&\le CM^{k_n}\|a_n(\cdot,s)^{k_n}\|_{L^\infty(\mathcal H_s^{\rm int})}\Eh(s)
\le CM^{k_n}s^{-n/(n-1)}\Eh(s).
\end{align*}
Here we take the supremum of the coefficient before applying
Cauchy--Schwarz. When the projection falls on a lower-order factor,
we use $h$ on both high-order fields and compensate in the coefficient.
\begin{align*}
\int h|\psi_I||\psi_H||\psi_{L_1,-}|
\prod_{q=2}^{k_n}|\psi_{L_q}|\dd x
&\le\|h\psi_I\|_2\|h\psi_H\|_2
\Big\|h^{-1}|\psi_{L_1,-}|\prod_{q=2}^{k_n}|\psi_{L_q}|\Big\|_\infty.
\end{align*}
The pointwise bound inside the last norm is
\[
 CM^{k_n}\frac{t}{s}t^{-n/2}
 \left(\frac{t^{1-n/2}}s\right)^{k_n-1}
 =CM^{k_n}a_n(t,s)^{k_n}
 \le CM^{k_n}s^{-n/(n-1)}.
\]
Integration in $s$ proves \eqref{eq:NL-int}.
In the exterior, a lower-order good component supplies the coefficient
\begin{equation}\label{eq:low-good-coef}
|\psi_{L_1,-}|\prod_{q=2}^{k_n}|\psi_{L_q}|
\le CM^{k_n}v^{-n/2-(k_n-1)(n-1)/2}
\la{1-u}^{-b(k_n-1)}\le CM^{k_n}t^{-3/2}.
\end{equation}
Weighted Cauchy--Schwarz gives the $t^{-3/2}$ term in \eqref{eq:NL-ext}.

If the high-order factor is good, set $B_L=\prod_{q=1}^{k_n}|\psi_{L_q}|$. Then
\begin{equation}\label{eq:young}
w|\psi_I||\psi_{H,-}|B_L
\le\eta(-w')|\psi_{H,-}|^2+C_\eta\frac{w^2}{-w'}|\psi_I|^2B_L^2.
\end{equation}
Using only \eqref{eq:all-decays} and the sharper ratio in
\eqref{eq:wprops} yields
\begin{equation}\label{eq:weight-ratio}
 \frac{w^2}{-w'}B_L^2
 \le CM^{2k_n}w\,v^{-k_n(n-1)}\la u^{1-k_n}
 \le CM^{2k_n}t^{-2}w.
\end{equation}
Here $k_n(n-1)=2$ and $k_n\ge1$. In dimension three the power
of $\la u$ is exactly zero. Summing \eqref{eq:young} with the
individual absorption constants chosen to give total coefficient
$\eta$ proves \eqref{eq:NL-ext}. Every step restricts to $u\le a$
with the same constants.
\end{proof}

\begin{remark}[The common time-decay mechanism]
The exterior nonlinear interaction without null structure would carry a
critical $t^{-1}$ high-energy coefficient. A low-order good factor improves
this to $t^{-3/2}$. A high-order good factor is instead absorbed by the
positive density $(-w')|\psi_{H,-}|^2$ and leaves the integrable $t^{-2}$
error. This argument is common to both three-dimensional quadratic channels,
to any fixed-coefficient mixture of them, and to the two-dimensional cubic
model.
\end{remark}

\section{Global existence on mixed domains and approximation}\label{sec:bootstrap}
\subsection{Local theory and the initial leaf}\label{sec:local}
Until Section~\ref{sec:approximation} we take $\psi_0\in C^\infty_c$.
The size of its support will play no role in the bounds for $\calB$.
We record the local facts needed to justify this order of proof.
The Fourier symbol of $H_m=-i\alpha^a\partial_a+m\beta$ is Hermitian
and its square is $(m^2+|\xi|^2)I$. Thus $U_m(t)=e^{-itH_m}$ is an
isometry on every $H^q$. The integral equation with data $f$ at $t_0$ is
\begin{equation}\label{eq:local-duhamel}
 \psi(t)=U_m(t-t_0)f+
 i\int_{t_0}^t U_m(t-\tau)\beta\op(\psi(\tau))\dd\tau .
\end{equation}
Let $\Phi$ denote the right side of \eqref{eq:local-duhamel}
and $B=2\|f\|_{H^4}+1$. On the closed radius-$B$ ball of
$C([t_0,t_0+d];H^4)$, the algebra inequality gives
\[
 \|\Phi(v)\|_{C_tH^4}\le\|f\|_{H^4}+CdB^{p_n},\qquad
 \|\Phi(v)-\Phi(w)\|_{C_tH^4}\le CdB^{k_n}\|v-w\|_{C_tH^4}.
\]
For $CdB^{k_n}\le1/2$, the ball is invariant and the iterates
$v_0=U_m(t-t_0)f$, $v_{j+1}=\Phi(v_j)$ converge there.
The lifespan depends only on the bound for $\|f\|_{H^4}$ and the
fixed coefficients. Time reversal of the integral gives the same
local result backwards.
For each integer $q\ge4$,
\begin{equation}\label{eq:tame-local}
 \|\op(f)\|_{H^q}\le C_q\|f\|_{H^4}^{k_n}\|f\|_{H^q}.
\end{equation}
In Fourier variables distribute $\la\xi^q$ onto one input at a time,
use Young's convolution inequality and
$\|\widehat f\|_1\le C\|f\|_{H^4}$. Conjugated factors satisfy the same
bound. Local $H^q$ existence and Gronwall in \eqref{eq:local-duhamel}
then propagate every available higher order throughout the $H^4$
lifespan. Time regularity follows from the equation.

For local uniqueness let $z$ be the difference of two solutions with
the same mass, bounded by $B$ on a truncated backward cone.
The source of its current is bounded in absolute value by
$CB^{k_n}|z|^2$. On a ball with center $y$ and shrinking radius
$\rho(t)=\rho_0-(t-t_0)>0$, the lateral contribution to the derivative
of $\int_{B(y,\rho(t))}|z|^2\dd x$ is
\[
 -\int_{\partial B(y,\rho(t))}
 z^\dagger(I+\alpha\cdot\nu)z\dd S\le0,
\]
where $\nu$ is the outward unit normal. Gronwall proves agreement
in the dependence cone of a disk of agreement. This also proves finite
propagation by comparison with zero. For any of our graphs $g$ with
Lipschitz constant $\kappa<1$ we have
\begin{equation}\label{eq:past}
 g(y)-\tau\ge g(x)-t+(1-\kappa)(t-\tau)
 \quad\text{if } |x-y|\le t-\tau,\quad 2\le\tau\le t.
\end{equation}
Thus backward cones from below a graph remain below it. In comparing
two solutions it is enough that the backward cone to their common
initial time be contained in both domains. In particular,
if $\operatorname{supp}\psi_0\subset B(0,R_0)$, then throughout any
existing mixed domain,
\begin{equation}\label{eq:support}
 \psi(t,x)=0\quad\text{when } |x|>R_0+t-2.
\end{equation}

\begin{lemma}[Transfer from the initial Cauchy slice]\label{lem:initial}
For sufficiently small $\varepsilon$ in \eqref{eq:data}, the smooth
solution exists on a neighborhood of the slab $2\le t\le5$ and satisfies
\begin{align}
 \Eh(s_0)+\Ee(T_0)&\le C_0\varepsilon^2,\label{eq:initial-energy}\\
 |\psi_I(t,x)|&\le C\varepsilon\la r^{|I|-(N+5)}
 \quad (2\le t\le5,\ |I|\le N).\label{eq:slab-pointwise}
\end{align}
The constants are independent of $m$ and $R_0$.
\end{lemma}
\begin{proof}
Apply Lemma~\ref{lem:weighted-fixedtime} on the local existence
interval, first only up to $\min(5,T)$ for each existing terminal
time $T$. If the maximal $H^4$ existence time were at most $5$,
the uniform bound on the existing part would yield a common positive
lifespan for data at times approaching it. Uniqueness and higher-order
persistence would then extend the smooth solution beyond that time.
Hence the solution exists slightly beyond $5$.
Lemma~\ref{lem:weighted-trace-initial} gives
\eqref{eq:initial-energy}, including the trace on the curved part.
For \eqref{eq:slab-pointwise}, use \eqref{eq:time-derivative-weight}
and the $H^2$ embedding on
$\la x^{N+5}\partial_t^q\partial_x^\alpha\psi$ for $q+|\alpha|\le N$.
Derivatives of this weight through order two are bounded by a constant
times the weight. Equation \eqref{eq:word-fixedslab} gives a bound
$C\varepsilon\la x^{|I|-(N+5)}$ for $|I|\le N$.
In particular this stronger slab bound suffices for
\eqref{eq:slab-pointwise} and the exterior localization in the main theorem.
\end{proof}

\subsection{Continuity and continuation}
We call $S$ admissible if a smooth solution exists on a relative
neighborhood of $\mathcal D_S$ in $\{t\ge2\}$, with the prescribed
initial datum. Any two such solutions agree on the intersection of
their mixed domains. By \eqref{eq:past} each backward cone down to
$t=2$ stays in both domains and has the same base data. This
argument requires past closure only for the mixed domains themselves.
The initial lemma gives admissible parameters strictly larger than $3$.

\begin{lemma}[Continuity of the mixed functional]\label{lem:bootstrap-continuity}
On any closed interval of admissible parameters starting at $3$,
$\calB$ is finite and continuous, with
$\calB(3)=\Eh(3)+\Ee(5)$.
\end{lemma}
\begin{proof}
Fix the largest parameter $S$ in the interval. Smoothness on the
existing domain and \eqref{eq:support} bound $E_{N+1}^{\rm ext}(t)$
for $5\le t\le T_S$. Indeed the nonzero portion of the closed exterior
region lies in a compact set. This auxiliary bound may depend on the
solution and $S$. Only the exterior part of the time slice is used.

For fixed $t$, consider the $L^2(S^{n-1})$-valued function
\[
 f_{I,t}(r)=r^{(n-1)/2}\sqrt{w(t-r)}\,\psi_I(t,r\,\cdot),
 \qquad r\ge t-1 .
\]
Radial differentiation costs one translation, and the coefficients
$r^{-1}$ and $w'/w$ are bounded. The half-line $H^1$ trace estimate
therefore gives
\[
 \sup_{a\le1}w(a)(t-a)^{n-1}
 \int_{S^{n-1}}|P_-\psi_I(t,(t-a)\omega)|^2\,d\omega
 \le C E_{N+1}^{\rm ext}(t)\quad (|I|\le N).
\]
Here $E_{N+1}^{\rm ext}$ is defined as in \eqref{eq:Eext} with $N+1$
in place of $N$. Thus, for $T_2\ge T_1\ge5$,
\begin{equation}\label{eq:flux-continuity}
 \sup_{a\le1}w(a)|\mathfrak F_N^{T_2}(a)-\mathfrak F_N^{T_1}(a)|
 \le C\int_{T_1}^{T_2}E_{N+1}^{\rm ext}(t)\,dt.
\end{equation}
The factor $2$ from $dv=2\,dt$ is included in $C$.
Since $|\sup f-\sup g|\le\sup|f-g|$, this proves the required
continuity without interchanging a limit and an unbounded supremum.
The other terms follow from local weighted regularity, moving-boundary
integration, and continuity of the running maximum of a continuous
function. The ghost bulk and every cone flux vanish at $T=5$.
\end{proof}

\begin{lemma}[Continuation at a finite mixed leaf]\label{lem:mixed-continuation}
Let $3<S_*<\infty$. For smooth compactly supported initial data as
above, suppose that every $3\le S<S_*$ is admissible and
$\sup_{S<S_*}\calB(S)<\infty$. Then $S_*+\eta$ is admissible for
some $\eta>0$.
\end{lemma}
\begin{proof}
Write $g=g_{S_*}$ and $\kappa=R_{S_*}/T_{S_*}<1$.
The union of the known domains is $2\le t<g(x)$ by monotonicity
and continuity in $S$. It is closed under passage to the causal past
down to time $2$ by \eqref{eq:past}. Equations \eqref{eq:all-decays}
and \eqref{eq:slab-pointwise} give a finite common bound $A_0$ on
all spatial derivatives through order four in this union, since
$4\le N-4$ and spatial translations are among the generators.

\smallskip\noindent
\emph{Uniform local data.}
Set $\theta=(1-\kappa)/4$ and take $0<R<1/8$ for now. At each $x_0$
put
\[
 h_0=(\kappa+\theta)R,\qquad d=\theta R,\qquad
 t_0=g(x_0)-h_0.
\]
Here $t_0>2$. The entire closed ball of radius $(1+\theta)R$ at
$t_0$ is inside the known domain, since
on this ball
\[
 g(x)-t_0\ge h_0-\kappa(1+\theta)R=\theta(1-\kappa)R>0.
\]
Let $f(x)=\psi(t_0,x)$ on that ball and let $P$ be its Taylor
polynomial of degree three at $x_0$. Choose a smooth cutoff
$\chi$ equal to one on the unit ball and supported in
$B(0,1+\theta)$, and a fixed smooth cutoff $\chi_0$ equal to one
on the unit ball and supported in $B(0,2)$. Use the data
\[
 f_{x_0,R}(x)=\chi_0(x-x_0)P(x)
       +\chi((x-x_0)/R)(f(x)-P(x)),
\]
extending the second summand by zero. These smooth compactly supported
data agree with $f$ on $B(x_0,R)$. Taylor's formula gives
$|\nabla^j(f-P)|\le C A_0R^{4-j}$ for $0\le j\le4$ on the larger
ball. The $L^2$ norm of the $j$th derivative of the second summand
is at most $C_\kappa A_0R^{4-j+n/2}$, and the first has $H^4$ norm
at most $CA_0$. Consequently the local theory of
Section~\ref{sec:local} supplies a common lifespan $\tau>0$ independent
of $x_0,R$. By \eqref{eq:tame-local} each such solution stays smooth
on that interval, even though its higher norms need not be uniform
in $R$.

\smallskip\noindent
\emph{Agreement on overlaps.}
Fix $R<\min(1/8,\tau/4)$. Restrict each solution to
\[
 t\ge t_0,\qquad |x-x_0|+t-t_0<R .
\]
For a point of this cone below $g$, the backward cone to $t_0$
remains below $g$ by \eqref{eq:past}. There the new solution agrees
with the original one. For a
point in the intersection of two such cones, take the backward cone
down to the later base time. Indeed, if $(t_i,x_i)$ are the two base centers, then for
$\max_i t_i\le\sigma\le t$ and $|y-x|\le t-\sigma$,
\[
 |y-x_i|+\sigma-t_i\le |x-x_i|+t-t_i<R\qquad (i=1,2).
\] Its bottom disk is contained in the later base disk,
which lies strictly below $g$. Both solutions there equal the
original one by the preceding argument. Local uniqueness on that
common backward cone now gives agreement at the chosen point, hence
throughout the overlap.

\smallskip\noindent
\emph{Coverage and regularity.}
Since $h_0+d=(1+\kappa)R/2<R$, the cone with center $x_0=x$ covers
the vertical segment $g(x)\le t\le g(x)+d$ with room to spare.
This construction works at the corner as well. For $0<\eta<1$,
\[
 0\le g_{S_*+\eta}(x)-g(x)\le (S_*+1)\eta
\]
by the bounds on the parameter derivatives of both branches. Take
$(S_*+1)\eta<d/2$. The glued solution is defined on a neighborhood
of the new domain and still satisfies \eqref{eq:support}, by
\eqref{eq:past} and comparison with zero. On this finite domain all
nonzero fields lie in the fixed ball $|x|\le R_0+T_{S_*+\eta}$.
The closed part of the domain in that ball has a finite subcover
by smooth solution neighborhoods. Hence derivatives of every fixed
order are bounded there and the corresponding weighted integrals on
the existing slices are finite. This gives the required persistence,
including order $N+4$, without presupposing a complete flat slice
at time $T_{S_*}$.
\end{proof}

\subsection{Closing the estimates for compactly supported data}
For $\varepsilon=0$ local uniqueness gives the global zero solution.
Assume $\varepsilon>0$.

Fix $K>0$ and suppose, on an existing interval, that
\begin{equation}\label{eq:BA}
\calB(S)\le K^2\varepsilon^2.
\end{equation}
Lemmas~\ref{lem:interior-decay}, \ref{lem:flat}, and \ref{lem:cone} apply
with $M=K\varepsilon$. Use Proposition~\ref{prop:nonlinear} in the exact
identity \eqref{eq:glue}, choose $\eta>0$ small enough to absorb the exterior
bulk term, and obtain, for every $s\le S$,
\begin{align}
&\Eh(s)+\Ee(T_s)+c\GN(T_s)\notag\\
&\quad\le C_0\varepsilon^2
+C(K\varepsilon)^{k_n}
  \int_{s_0}^s\tau^{-n/(n-1)}\Eh(\tau)\dd\tau\notag\\
&\qquad +C(K\varepsilon)^{k_n}\int_{T_0}^{T_s}t^{-3/2}\Ee(t)\dd t\notag\\
&\qquad +C(K\varepsilon)^{2k_n}\int_{T_0}^{T_s}t^{-2}\Ee(t)\dd t.
\label{eq:energy-improve}
\end{align}
All displayed time weights are integrable because $n/(n-1)>1$ for $n\in\{2,3\}$. By \eqref{eq:BA},
\begin{equation}\label{eq:energy-improve2}
\sup_{s_0\le s\le S}\Eh(s)+\sup_{T_0\le t\le T_S}\Ee(t)+c\GN(T_S)
\le C_{\rm init}\varepsilon^2+C_1(K\varepsilon)^{p_n+1}+C_2(K\varepsilon)^{2p_n}.
\end{equation}
The constant $C_{\rm init}$ in \eqref{eq:energy-improve2}
absorbs the fixed factor incurred by taking separate suprema of
the nonnegative terms.
Now apply the truncated identity \eqref{eq:cone-stokes} on $u\le a$. The
nonlinear estimate \eqref{eq:NL-ext} holds on that subregion and its good-component
term is absorbed by $G_{N,a}$. We obtain uniformly in $a\le1$
\begin{equation}\label{eq:flux-improve}
\sup_{a\le1}w(a)\Fn^{T_S}(a)
\le C_{\rm init}\varepsilon^2+C_1(K\varepsilon)^{p_n+1}+C_2(K\varepsilon)^{2p_n}.
\end{equation}
Combining \eqref{eq:energy-improve2} and \eqref{eq:flux-improve},
\begin{equation}\label{eq:bootstrap-improve}
\calB(S)\le C_*\varepsilon^2+C_*(K\varepsilon)^{p_n+1}+C_*(K\varepsilon)^{2p_n}.
\end{equation}
Choose $K$ once and for all so that $K^2\ge4C_*$ and also
$K^2\ge4C_0$. Then choose $\varepsilon_0>0$, below the local-transfer
threshold, so that
\begin{equation}\label{eq:explicit-smallness}
 C_*\big[(K\varepsilon_0)^{k_n}+(K\varepsilon_0)^{2k_n}\big]\le\tfrac14.
\end{equation}
Indeed $p_n+1=k_n+2$ and $2p_n=2k_n+2$, so division of
\eqref{eq:bootstrap-improve} by $K^2\varepsilon^2$ gives at most
$1/4+1/4=1/2$. This strictly improves \eqref{eq:BA}.
At $S=3$ the initial bound is at most $K^2\varepsilon^2/4$.
Continuity from Lemma~\ref{lem:bootstrap-continuity} now rules out
a first parameter with $\calB(S)=K^2\varepsilon^2$.
The admissible parameters form an interval by nesting. If its
supremum were finite, Lemma~\ref{lem:mixed-continuation} would
produce an admissible parameter beyond that supremum.
Since $g_S(x)\ge S$, these domains exhaust $\{t\ge2\}$.
No smallness condition on the support radius has been used.

For the compactly supported solutions we have thus proved
$\sup_{S\ge3}\calB(S)\le C\varepsilon^2$, independently of $R_0$.
Equations \eqref{eq:all-decays} and \eqref{eq:slab-pointwise} give
\eqref{eq:uniform-full}, \eqref{eq:uniform-good} and
\eqref{eq:uniform-good-exterior}, also for $\psi_I$ with $|I|\le N-3$.
The exterior ordinary estimate follows from \eqref{eq:flat-sob}.
For $2\le t\le5$, the stronger bound in the proof of
Lemma~\ref{lem:initial} is $C\varepsilon\la r^{-8}$ at these orders,
which controls all the required denominators (including the exterior weights).

\subsection{Passage to noncompact data at the top order}\label{sec:approximation}
Set $K_0=N+4$, $L=N+5$, $W=\la x^L$, and let $X$ be the space
of spinors for which
\[
 \|f\|_X=\sum_{|\alpha|\le K_0}\|W\partial_x^\alpha f\|_2
\]
is finite. This is the norm in \eqref{eq:data}. It is equivalent to
$\|Wf\|_{H^{K_0}}$, by the product rule and the bounds
$|\partial^\alpha W^{\pm1}|\le C_{\alpha,L}W^{\pm1}$.
Cutting off at radius $R$ gives convergence in $X$ as $R\to\infty$
because a cutoff derivative of order $j$ contributes $O(R^{-j})$ times a
weighted tail. For each fixed cutoff, mollification converges in the
same norm because the weight is bounded on the enlarged compact
support. Take $\psi_{0,j}\in C_c^\infty$ tending to $\psi_0$ in $X$.
We may arrange $\|\psi_{0,j}\|_X\le\varepsilon$ by multiplying each
nonzero approximant by $\min(1,\varepsilon/\|\psi_{0,j}\|_X)$.
The zero-data case has already been settled.

Fix the mass. Write $\psi_j$ for the global smooth solution with datum
$\psi_{0,j}$. Complete flat slices are now available for every $j$.
For $2\le t\le T<\infty$ define
\[
 A_j(t)=\max_{|\beta|\le N-4}\|\partial_x^\beta\psi_j(t)\|_\infty,
 \qquad Y_j(t)^2=\sum_{|\alpha|\le K_0}
              \|W\partial_x^\alpha\psi_j(t)\|_2^2.
\]
By the low-order estimates just proved, $A_j(t)\le C\varepsilon$,
independently of $j,m,t$. In each differentiated monomial put the
weight on a factor of maximal derivative order. Every other factor
has order at most $\lfloor K_0/2\rfloor\le N-4$ for $N\ge12$.
Consequently
\[
 \|\op(\psi_j(t))\|_X\le C A_j(t)^{k_n}Y_j(t).
\]
Applying the weighted energy identity \eqref{eq:weighted-ham-energy}
and then Gronwall gives
\begin{equation}\label{eq:uniform-top}
 \frac{d}{dt}Y_j^2\le C(1+A_j^{k_n})Y_j^2,\qquad
 \sup_j\sup_{2\le t\le T}\|\psi_j(t)\|_X\le C_T\varepsilon .
\end{equation}
Here $C_T$ is independent of the mass and all support radii. It may
grow with $T$.

For $f,g\in X$, applying \eqref{eq:telescoping} to the differentiated
products, including conjugated factors,
gives
\begin{equation}\label{eq:weighted-difference}
 \|\op(f)-\op(g)\|_X
 \le C(\|f\|_X+\|g\|_X)^{k_n}\|f-g\|_X.
\end{equation}
For each splitting $\alpha_1+\cdots+\alpha_{p_n}=\alpha$,
the $j$th summand in \eqref{eq:telescoping} contains
$\partial_x^{\alpha_j}(f-g)$ or its conjugate, and all other inputs
are derivatives of $f$ or $g$. Place a factor of maximal order
in weighted $L^2$.
If it is not the difference, the difference has at most
$\lfloor K_0/2\rfloor$ derivatives and is bounded in $L^\infty$
by $C\|f-g\|_{H^{K_0}}$. This proves the same bound in either case.
Write $z=\psi_i-\psi_j$ and $Y[z]^2=\sum_{|\alpha|\le K_0}
\|W\partial_x^\alpha z\|_2^2$. The difference has the same linear
operator and source $\op(\psi_i)-\op(\psi_j)$. Thus
\[
 \frac{d}{dt}Y[z]^2
 \le C\big(1+(\|\psi_i\|_X+\|\psi_j\|_X)^{k_n}\big)Y[z]^2 .
\]
By \eqref{eq:uniform-top} this yields
\begin{equation}\label{eq:cauchy-X}
 \sup_{2\le t\le T}\|\psi_i(t)-\psi_j(t)\|_X
 \le C_T\|\psi_{0,i}-\psi_{0,j}\|_X\longrightarrow0.
\end{equation}
The limits in $C([2,T];X)$ agree as $T$ varies. The equation gives
convergence of $\partial_t\psi_j$ in $C([2,T];H^{K_0-1})$. Hence the
limit is a global solution with the asserted regularity and initial
value. Local uniqueness in $H^4$ implies uniqueness in the stated class.

Repeated substitution of the equation expresses a mixed derivative of
total order $l$ as a sum of products of spatial derivatives with total
order at most $l$ (see Appendix~\ref{app:weighted-transfer}).
For $l\le N$ the margin $K_0-l\ge4>n/2$ and Sobolev embedding give
uniform convergence of these derivatives on compact spacetime sets.
The same holds for all commuted fields of order at most $N$, since
their coefficients are locally bounded. In particular the pointwise
estimates pass to the limit.

To transfer the entire functional, fix $S$ and choose independently
$s\in[3,S]$, $t\in[5,T_S]$ and $a\le1$. Apply Fatou's lemma to the
sum of the four nonnegative integrals on their disjoint measure spaces,
using \eqref{eq:coercive} for the first one. The remaining three
integrands are nonnegative by $w>0$ and $-w'>0$. The cone uses the
positive measure $r^{n-1}\dd v\dd\omega$. All the integrands converge
pointwise (almost everywhere for the spatial projectors) by the
local convergence of the commuted fields. In particular, the
parametrization in \eqref{eq:flux} maps each fixed $(a,v,\omega)$
to the same spacetime point for every approximant. The cone
integral is thus a limit of traces, without appealing to a trace
of an arbitrary spacetime $L^2$ limit. This gives
\[
 \Eh(s)+\Ee(t)+\GN(T_S)+w(a)\Fn^{T_S}(a)
 \le \liminf_{j\to\infty}\mathcal B_N[\psi_j](S)
 \le C\varepsilon^2 .
\]
Taking the three independent suprema and then the supremum over $S$
proves the global mixed bound. This order of operations requires no
exchange of a limit with the supremum over the unbounded cone family.
This proves the existence, uniqueness, ordinary and projected pointwise
estimates (including their exterior refinements) of Theorem~\ref{thm:main}
for all the data in \eqref{eq:data}.

\section{Uniform flat-slice control, mass-refined decay and scattering}\label{sec:scattering}
\subsection{Uniform control at the energy order}\label{sec:flat-top}
\begin{proposition}[Absolute current and complete flat-slice bounds]\label{prop:flat-top}
Under the hypotheses of Theorem~\ref{thm:main}, with $\rho$ as in
\eqref{eq:rho} and $S_I$ as in \eqref{eq:current}, one has
\begin{align}
 \sup_{T\ge2}\sum_{|I|\le N}\int_{\R^n}\rho(T-r)|\psi_I(T,x)|^2\dd x
 &\le C\varepsilon^2,\label{eq:flat-jet-top}\\
 \sum_{|I|\le N}\int_2^\infty\int_{\R^n}\rho(t-r)|S_I(t,x)|\dd x\dd t
 &\le C\varepsilon^2.\label{eq:absolute-source-top}
\end{align}
In particular \eqref{eq:flat-top-main} holds independently of any
$L^1_tH^{N-3}_x$ bound for the nonlinear source.
\end{proposition}
\begin{proof}
First consider the smooth compactly supported approximants from
Section~\ref{sec:approximation}. On the initial slab $2\le t\le5$,
\eqref{eq:time-derivative-weight} and \eqref{eq:word-fixedslab}, together
with $\sqrt\rho\le C\la r^b$ and $N+b\le N+5$, bound the weighted
$L^2$ norms of all commuted fields through order $N$ by $C\varepsilon$.
In each commuted product put a factor of maximal order in weighted $L^2$
and the remaining factors (of order at most $\lfloor N/2\rfloor$) in
ordinary $L^\infty$ using Lemma~\ref{lem:initial}. By Cauchy--Schwarz,
\[
 \sum_{|I|\le N}\int_2^5\int_{\R^n}\rho|S_I|\dd x\dd t
 \le C\varepsilon^{p_n+1}.
\]
For any $T\ge5$, the interior portion of $5\le t\le T$ has
$s^2=(t-r)(t+r)\ge 2t-1\ge9$ and $s\le T$; the exterior portion is
contained in $5\le t\le T_S=(S^2+1)/2$ with $S=T$. The absolute versions of
\eqref{eq:NL-int} and \eqref{eq:NL-ext} on $\mathcal D_T$ therefore
bound the remaining integral by $C\varepsilon^2$, taking $\eta=1$,
$M=C\varepsilon$ and using the uniform mixed bound already proved in
Section~\ref{sec:bootstrap}. All the time weights there are integrable.
The change of measure in the interior is precisely
$\dd t\dd x=(s/t)\dd s\dd x$. We have thus obtained
\eqref{eq:absolute-source-top} for the smooth solution by monotone convergence
as $T\to\infty$.

The continuous weight \eqref{eq:rho} produces no interface distribution.
Integrating the weighted current over a complete flat slab gives
\[
 \sum_{|I|\le N}\int_{\R^n}\rho(T-r)|\psi_I(T,x)|^2\dd x
 \le \sum_{|I|\le N}\int_{\R^n}\rho(2-r)|\psi_I(2,x)|^2\dd x
   +\sum_{|I|\le N}\int_2^T\int_{\R^n}\rho|S_I|\dd x\dd t,
\]
after dropping the nonnegative density $2(-\rho')|P_-\psi_I|^2$.
The initial term is $O(\varepsilon^2)$ by the same initial jet bounds.
Finite propagation justifies the integration for these approximants.
All constants are uniform in the support radius and in $m$. For general
data apply Fatou's lemma to the nonnegative integrands on each fixed slab
or slice, using the convergence of commuted fields and their sources from
Section~\ref{sec:approximation}; then take the supremum of terminal times.
Finally, $\rho\ge1$ and spatial translations are among the commutators,
so the inhomogeneous $H^N$ norm is bounded by the left side of
\eqref{eq:flat-jet-top} to the power $1/2$, up to a fixed norm-equivalence
constant.
\end{proof}

\subsection{A mass factor in the interior}
Let $|I|\le N-4$ and let $F_I$ be the commuted source in
\eqref{eq:commuted}. Define the semi-hyperboloidal tangential derivatives
$\underline\partial_a=\partial_a+(x_a/t)\partial_t=t^{-1}L_a$.
The commuted equation gives the exact identity
\begin{equation}\label{eq:mass-hyperbolic}
m\psi_I=i\gamma^0A\partial_t\psi_I+i\gamma^a\underline\partial_a\psi_I+F_I.
\end{equation}
The full matrix bound \eqref{eq:A-decay} applies to $\partial_t\psi_I$
since $|I|+1\le N-3$, and gives $|A\partial_t\psi_I|\le C\varepsilon t^{-n/2}$.
Since $L_a\psi_I=\widehat L_a\psi_I+\alpha^a\psi_I/2$, the ordinary part of
\eqref{eq:interior-decay} gives
$|\underline\partial_a\psi_I|\le C\varepsilon t^{-n/2}s^{-1}$.
At $r>0$, Lemma~\ref{lem:null} and the commuted interior pointwise
bounds give
\begin{equation}\label{eq:Finterior}
|F_I|\le C\varepsilon^{p_n}t^{-n/2}(t^{1-n/2}/s)^{k_n}
\le C\varepsilon^{p_n}t^{-n/2}.
\end{equation}
The bound for the source extends to $r=0$ by continuity.
Hence
\begin{equation}\label{eq:m-inner}
m|\psi_I|\le C\varepsilon t^{-n/2},\qquad u\ge1,\ s\ge3,\quad |I|\le N-4.
\end{equation}

\subsection{A mass factor in the exterior}
On $t\ge5$, $u\le1$ the commuted Hamiltonian equation in polar coordinates is
\begin{equation}\label{eq:hamilton}
(\partial_t+\alpha\cdot\nabla)\psi_I=-im\beta\psi_I+i\beta F_I,
\qquad
\alpha\cdot\nabla=\alpha^r\partial_r+\frac1r\alpha\cdot\nabla_{S^{n-1}}.
\end{equation}
Projecting with $P_-$ and using $P_-\alpha^r=-P_-$ and
$P_-\beta=\beta P_+$ gives
\begin{equation}\label{eq:mass-null}
m\beta\psi_{I,+}=i(\partial_t-\partial_r)\psi_{I,-}
+\frac i r P_-(\alpha\cdot\nabla_{S^{n-1}})\psi_I+P_-\beta F_I.
\end{equation}
The projector is constant along the radial null directions, so the first
term is bounded by $C\varepsilon v^{-n/2}\la{1-u}^{-1}$ by
\eqref{eq:cone-pointwise} for words of length at most $|I|+1\le N-3$.
For the angular term use
$(\nabla_{S^{n-1}})_a=\sum_b\omega_b\Omega_{ba}$, where
$\Omega_{ba}=-\Omega_{ab}$ and $\Omega_{aa}=0$.
Ordinary rotations differ from modified rotations by bounded constant
spin matrices. By \eqref{eq:flat-sob} this term is bounded by
$C\varepsilon v^{-(n+1)/2}\la{1-u}^{-b}$.
All factors in the commuted null estimate have order at most $|I|$.
Consequently $|F_I|\le C\varepsilon^{p_n}v^{-n/2-1}\la{1-u}^{-1}$
by $k_n(n-1)/2=1$.
Therefore $m|\psi_{I,+}|\le C\varepsilon v^{-n/2}$, and $m\le1$ and
\eqref{eq:cone-pointwise} give the same bound for $m|\psi_{I,-}|$.
The remaining region is in the fixed initial slab,
where $m\le1$ and Lemma~\ref{lem:initial} suffice. This proves
\eqref{eq:uniform-mass} at all claimed commuted orders. Combining it with
\eqref{eq:uniform-full} gives \eqref{eq:mass-min}.

\subsection{Scattering in \texorpdfstring{$H^{N-3}$}{H(N-3)}}
For $n=2$, $\lambda\in\R$ makes $\overline\psi\op(\psi)=\lambda(\bpsi\psi)^2\in\R$,
so conservation of the zero-order charge gives
\begin{equation}\label{eq:charge-2d}
\|\psi(t)\|_2=\|\psi(2)\|_2.
\end{equation}
For $n=3$ the charge need not be conserved, but
\begin{equation}\label{eq:charge-3d}
\left|\frac{\dd}{\dd t}\|\psi(t)\|_2^2\right|
\le C\|\psi_-(t)\|_\infty\|\psi(t)\|_2^2
\le C\varepsilon t^{-3/2}\|\psi(t)\|_2^2.
\end{equation}
These flat-slice current identities hold for the general data by
approximation or the unweighted Hamiltonian energy identity. Thus
Gronwall gives $\sup_{t\ge2}\|\psi(t)\|_2\le C\varepsilon$ uniformly.

We now use the pointwise estimates for all translation derivatives,
not only for the undifferentiated field. Put $q=N-3$. By the final
bounds of Section~\ref{sec:bootstrap}, for $|\alpha|\le q$,
\begin{equation}\label{eq:scattering-derivative-decay}
 \|\partial_x^\alpha\psi(t)\|_\infty
 \le C\varepsilon t^{-(n-1)/2},\qquad
 \|P_-\partial_x^\alpha\psi(t)\|_\infty
 \le C\varepsilon t^{-n/2}.
\end{equation}
The latter is an essential supremum on $r>0$. The projector
acts after differentiation. For any spatial multi-index
$|\alpha|\le q$, expand $\partial_x^\alpha\op(\psi)$ first by the
product rule and only then use the bilinear decomposition of
Lemma~\ref{lem:null}. Every factor has at most $q$ derivatives, so
we may put the projected factor in $L^\infty$ and any one of the
other factors in $L^2$, estimating the rest in ordinary $L^\infty$.
There is always another factor since $p_n\ge2$. This yields
\begin{align}\label{eq:source-Hq}
 \|\op(\psi)(t)\|_{H^q}
 &\le C\varepsilon^{k_n}t^{-n/2-(k_n-1)(n-1)/2}\|\psi(t)\|_{H^q}\notag\\
 &= C\varepsilon^{k_n}t^{-3/2}\|\psi(t)\|_{H^q}.
\end{align}
At this order every factor admits a pointwise bound, so the
$L^2$ factor can be chosen independently of the derivative count.

The symbol identity $H_m(\xi)^2=(m^2+|\xi|^2)I$ gives
$\|H_m f\|_2^2=\|\nabla f\|_2^2+m^2\|f\|_2^2$, so the self-adjoint
Fourier multiplier on $L^2$ has domain $H^1$, also at $m=0$.
Its group $U_m(t)=e^{-itH_m}$ is an isometry on $H^q$, since the scalar Sobolev
multiplier commutes with its matrix symbol. The global high-regularity
solution already exists on every complete time
slice, and Proposition~\ref{prop:flat-top} gives
$\sup_{t\ge2}\|\psi(t)\|_{H^N}\le C\varepsilon$, hence the same at order
$q$. Substitution into \eqref{eq:source-Hq} gives
\begin{equation}\label{eq:F-L1L2}
 \|\op(\psi)(t)\|_{H^q}\le C\varepsilon^{p_n}t^{-3/2}.
\end{equation}
Duhamel's formula for \eqref{eq:hamilton} therefore defines a convergent
Bochner integral in $H^q$ given by
\begin{equation}\label{eq:scattering-state}
\psi_{\mathrm{sc}}^{(m)}=\psi_0+i\int_2^\infty U_m(2-\tau)\beta\op(\psi(\tau))\dd\tau.
\end{equation}
Its tail satisfies
\[
 \|\psi(t)-U_m(t-2)\psi_{\mathrm{sc}}^{(m)}\|_{H^q}
 \le C\varepsilon^{p_n}\int_t^\infty\tau^{-3/2}\dd\tau
 \le C\varepsilon^{p_n}\la t^{-1/2}.
\]
The limit of $U_m(2-t)\psi(t)$ in $H^q$ is unique, and is also the
unique $L^2$ scattering state by unitarity on $L^2$ and the continuous
embedding $H^q\subset L^2$. All constants are uniform in $m$.
This proves \eqref{eq:scattering-main} and completes the proof of
Theorem~\ref{thm:main}.\qed

\subsection{Variation of the mass}\label{sec:variation}
Write $\psi_m$ and $\psi_{m'}$ for solutions with the same initial
spinor and couplings, and set
\[
 z=\psi_m-\psi_{m'},\qquad \mu=|m-m'|,\qquad
 F_\nu=\op(\psi_\nu)\quad(\nu=m,m'),\qquad q=N-3.
\]
The case $\mu=0$ follows from uniqueness, so assume $0<\mu\le1$. We begin with a
comparison that requires only the ordinary decay in
\eqref{eq:scattering-derivative-decay}. Set $D(t)=\|z(t)\|_{H^q}$.
In each differentiated term of \eqref{eq:telescoping}, place the
difference in $L^2$ and all other inputs in $L^\infty$. Since
$k_n(n-1)/2=1$, this gives
\begin{equation}\label{eq:source-mass-difference}
 \|F_m(t)-F_{m'}(t)\|_{H^q}
 \le C\varepsilon^{k_n}t^{-1}D(t).
\end{equation}
The difference equation and the common initial value give
\[
 \D_m z=F_m-F_{m'}-(m-m')\psi_{m'},\qquad z(2)=0 .
\]
By Duhamel and Theorem~\ref{thm:main},
$D(t)\le\int_2^t(\theta D(\tau)/\tau+C\mu\varepsilon)\dd\tau$,
where $\theta=C\varepsilon^{k_n}\le1/2$ after decreasing
$\varepsilon_0$. Gronwall yields
\begin{equation}\label{eq:solution-mass-difference}
 D(t)\le C\mu\varepsilon t^\theta\int_2^t\tau^{-\theta}\dd\tau
 \le C\mu\varepsilon t .
\end{equation}
For $b\in\R$ the bounded perturbation $H_m-H_{m'}=(m-m')\beta$
gives
\begin{equation}\label{eq:group-mass-difference}
\begin{split}
 U_m(b)-U_{m'}(b)
 &=-i(m-m')\int_0^b U_m(b-a)\beta U_{m'}(a)\dd a,\\
 \|U_m(b)-U_{m'}(b)\|_{H^q\to H^q}&\le\mu|b|.
\end{split}
\end{equation}
Differentiate $U_m(b-a)U_{m'}(a)$ on $H^{q+1}$, then use density
and unitarity on $H^q$. The integral is oriented for $b<0$.
The two copies of $\psi_0$ in \eqref{eq:scattering-state} cancel
exactly. Split the integrals at $T\ge2$. By \eqref{eq:F-L1L2}
and \eqref{eq:group-mass-difference},
\begin{align}
 \|\psi_{\rm sc}^{(m)}-\psi_{\rm sc}^{(m')}\|_{H^q}
 &\le\int_2^T\|F_m(\tau)-F_{m'}(\tau)\|_{H^q}\dd\tau\notag\\
 &\quad+C\varepsilon^{p_n}\big(\mu T^{1/2}+T^{-1/2}\big).
 \label{eq:scattering-split}
\end{align}
Indeed, the group difference contributes at most
$C\mu\varepsilon^{p_n}\int_2^T(\tau-2)\tau^{-3/2}\dd\tau$,
and the two tails cost $C\varepsilon^{p_n}T^{-1/2}$.

By \eqref{eq:source-mass-difference} and
\eqref{eq:solution-mass-difference}, the first integral on the right
of \eqref{eq:scattering-split} is at most $C\mu\varepsilon^{p_n}T$.
Taking $T=2\mu^{-2/3}$ already gives
$C\varepsilon^{p_n}\mu^{1/3}$. To improve the exponent, we exploit
the null structure in that integral.

\begin{proposition}[Projected difference estimate]\label{prop:mass-difference}
Under the assumptions of Corollary~\ref{cor:mass}, put $q=N-3$.
For $t\ge2$,
\begin{align}
 \max_{|\alpha|\le q}\|P_-\partial_x^\alpha z(t)\|_\infty
 &\le C\mu\varepsilon t^{1-n/2},\label{eq:good-mass-difference}\\
 \|F_m(t)-F_{m'}(t)\|_{H^q}
 &\le C\mu\varepsilon^{p_n}t^{-1/2}.\label{eq:sharp-source-difference}
\end{align}
\end{proposition}
\begin{proof}
Appendix~\ref{app:mass} proves \eqref{eq:good-mass-difference}
by applying the current identity to commuted differences, specifically
Lemmas~\ref{lem:Q} and \ref{lem:two-level}.
Here we deduce \eqref{eq:sharp-source-difference}. Differentiate
through order $q$, telescope by \eqref{eq:telescoping}, and apply
\eqref{eq:null-unified-gamma}. Each term has one difference input.
If the projection acts on this input, put it in $L^\infty$ using
\eqref{eq:good-mass-difference}, another input in $L^2$ with norm
$O(\varepsilon)$, and the remaining $k_n-1$ in ordinary $L^\infty$.
If the projection acts on an undifferenced input, put that input in
$L^\infty$ by \eqref{eq:scattering-derivative-decay} and use
\eqref{eq:solution-mass-difference} in $L^2$ for the difference.
Both bounds equal, up to a constant,
\[
 (\mu t)\varepsilon^{p_n}t^{-n/2-(k_n-1)(n-1)/2}
 =\mu\varepsilon^{p_n}t^{-1/2}.
\]
This argument also covers the cubic term with the difference in the
third slot. In that case the projection acts inside the bilinear.
\end{proof}

\begin{proof}[Conclusion of the proof of Corollary~\ref{cor:mass}]
With the projected estimate \eqref{eq:sharp-source-difference}, the
first integral in \eqref{eq:scattering-split} is bounded by
$C\mu\varepsilon^{p_n}\int_2^T\tau^{-1/2}\dd\tau
\le C\mu\varepsilon^{p_n}T^{1/2}$. Consequently
\[
 \|\psi_{\rm sc}^{(m)}-\psi_{\rm sc}^{(m')}\|_{H^q}
 \le C\varepsilon^{p_n}\big(\mu T^{1/2}+T^{-1/2}\big).
\]
Taking $T=2/\mu$ proves \eqref{eq:holder} throughout $[0,1]$,
including comparison with zero mass.
\end{proof}

\begin{remark}[Higher-order scattering states and interpolation]\label{rem:interpolate}
Although the direct time-integrable source estimate is at order $q=N-3$,
the scattering state belongs to $H^N$ and satisfies
$\|\psi_{\rm sc}^{(m)}\|_{H^N}\le C\varepsilon$ uniformly in $m$.
Indeed, $U_m(2-t)\psi_m(t)$ is bounded in $H^N$ by
\eqref{eq:flat-top-main} and converges strongly in $H^q$ to the scattering
state. A weakly convergent subsequence in $H^N$ must have that same limit,
so weak lower semicontinuity of the norm gives the assertion.
Consequently, for $0\le\vartheta<1$ and $s_\vartheta=q+3\vartheta$,
Sobolev interpolation yields
\begin{align}
 \|\psi_m(t)-U_m(t-2)\psi_{\rm sc}^{(m)}\|_{H^{s_\vartheta}}
 &\le C\varepsilon^{p_n(1-\vartheta)+\vartheta}
              \la t^{-(1-\vartheta)/2},\label{eq:interpolated-scattering}\\
 \|\psi_{\rm sc}^{(m)}-\psi_{\rm sc}^{(m')}\|_{H^{s_\vartheta}}
 &\le C\varepsilon^{p_n(1-\vartheta)+\vartheta}
              |m-m'|^{(1-\vartheta)/2}.\label{eq:interpolated-holder}
\end{align}
For both inequalities, interpolate the $H^q$ estimate
\eqref{eq:scattering-main} or \eqref{eq:holder} with the $O(\varepsilon)$
bound in $H^N$. This gives strong scattering and continuity at every
order $s_\vartheta<N$, but does not establish convergence or a positive
H\"older exponent at the endpoint $H^N$ itself.
\end{remark}

\section{Comparison of the three channels}\label{sec:comparison}

Table~\ref{tab:channels} separates the common first-order argument from
the dimension- and channel-specific properties. All three nonlinearities
are covered by the \emph{same} commuted null-form estimate of Lemma~\ref{lem:null}
and hence by the same mixed-foliation bootstrap.
\begin{table}[htbp]
\caption{Properties of the individual channels}\label{tab:channels}
\small
\setlength{\tabcolsep}{4pt}
\renewcommand{\arraystretch}{1.13}
\begin{tabularx}{\linewidth}{@{}P{.29\linewidth}YYY@{}}
\toprule
Feature & 3D scalar & 3D pseudoscalar & 2D Soler\\
\midrule
Nonlinearity & $(\bar\psi\psi)c_S$ & $(\bar\psi i\gamma^5\psi)c_P$ & $\lambda(\bar\psi\psi)\psi$\\
Degree $p_n$ & $2$ & $2$ & $3$\\
Spinor space & $\C^4$ & $\C^4$ & $\C^2$\\
Characteristic null form & yes & yes & yes\\
Spinorial commutation & stable & stable & stable\\
Outgoing flux density & $r^2|\psi_-|^2$ & $r^2|\psi_-|^2$ & $r|\psi_-|^2$\\
Angular cross-section & $S^2$ & $S^2$ & $S^1$\\
Interior ordinary decay & $t^{-1/2}s^{-1}$ & $t^{-1/2}s^{-1}$ & $s^{-1}$\\
Good-component decay & $v^{-3/2}$ & $v^{-3/2}$ & $v^{-1}$\\
Interior nonlinear weight & $s^{-3/2}$ & $s^{-3/2}$ & $s^{-2}$\\
Exterior error weights & $t^{-3/2},t^{-2}$ & $t^{-3/2},t^{-2}$ & $t^{-3/2},t^{-2}$\\
Zero-order charge & generally not conserved & generally not conserved & conserved\\
Same-branch vanishing at equal momenta ($m>0$) & no & yes & no for $\beta$\\
\bottomrule
\end{tabularx}
\end{table}

For a mixture of the two three-dimensional channels the source estimate
is additive, with its constant controlled by $|c_S|+|c_P|$. The spectral
property in the last row of Table~\ref{tab:channels} need not survive
this addition.

\subsection{Massive spectral cancellation in the three-dimensional channels}
The projectors $P_\pm(\omega)$ refer to a physical direction.
For $m>0$ the spectral projectors in Fourier space are given by
\begin{equation}\label{eq:spectral-projectors}
H_m(\xi)=\alpha\cdot\xi+m\beta,\quad
\Lambda_m(\xi)=\sqrt{m^2+|\xi|^2},\quad
\Pi_\sigma^m(\xi)=\frac12\left(I+\sigma\frac{H_m(\xi)}{\Lambda_m(\xi)}\right),\quad \sigma=\pm1.
\end{equation}
The following proposition recalls the algebra behind Li's same-branch
estimate \cite{LiDivCurl2026}.
The factor $i$ in our pseudoscalar convention preserves the operator
norm. We include the computation to distinguish this frequency-space
cancellation from Lemma~\ref{lem:null}. It plays no role in closing
the mixed energy bounds.

\begin{proposition}[Channel-dependent massive nullity]\label{prop:mass-spectral}
Assume $n=3$, $m>0$, and put $B_S=\beta$, $B_P=i\beta\gamma^5$. Then
\begin{align}
\Pi_\sigma^m(\xi)B_P\Pi_\sigma^m(\xi)&=0,\label{eq:pseudo-diagonal}\\
\Pi_\sigma^m(\xi)B_S\Pi_\sigma^m(\xi)
&=\sigma\frac{m}{\Lambda_m(\xi)}\Pi_\sigma^m(\xi).\label{eq:scalar-diagonal}
\end{align}
In particular, for $|\xi|,|\eta|\le K\ll m$,
\begin{equation}\label{eq:pseudo-Km}
\|\Pi_\sigma^m(\eta)B_P\Pi_\sigma^m(\xi)\|_{\mathrm{op}}
\le C\frac{|\xi-\eta|}{m}\le C\frac Km.
\end{equation}
There is no analogous vanishing same-branch factor in the scalar channel at $|\xi|\ll m$.
\end{proposition}
\begin{proof}
Because $[\gamma^5,\alpha^a]=0$, $\{\beta,\gamma^5\}=0$, and $\{\beta,\alpha^a\}=0$, we have
$\{B_P,H_m(\xi)\}=0$. Hence
$B_P\Pi_\sigma^m(\xi)=\Pi_{-\sigma}^m(\xi)B_P$, implying \eqref{eq:pseudo-diagonal}.
Restricting $\{\beta,H_m(\xi)\}=2mI$ to the $\sigma$ spectral
subspace gives \eqref{eq:scalar-diagonal}. At different momenta
the diagonal identity gives
\begin{align*}
\Pi_\sigma^m(\eta)B_P\Pi_\sigma^m(\xi)
=\Pi_\sigma^m(\eta)B_P\big[\Pi_\sigma^m(\xi)-\Pi_\sigma^m(\eta)\big].
\end{align*}
Since $\|H_m(\xi)\|_{\rm op}=\Lambda_m(\xi)$, differentiation gives
\[
 \|\partial_{\xi_a}\Pi_\sigma^m(\xi)\|_{\rm op}
 \le \tfrac12\left(\frac1{\Lambda_m(\xi)}
              +\frac{|\xi_a|}{\Lambda_m(\xi)^2}\right)\le\frac1m .
\]
The mean value bound proves \eqref{eq:pseudo-Km}.
In the scalar case the diagonal symbol at $\xi=0$ is
$\sigma\Pi_\sigma^m(0)$, of norm one. The scalar computation also
applies to the two-dimensional bilinear in the cubic equation.
\end{proof}

\begin{remark}[Scope of the $K/m$ gain]
The bound \eqref{eq:pseudo-Km} concerns two low frequencies on the
same energy branch. It gives no such factor for opposite branches.
In a mixed interaction the scalar part may contribute at leading order.
An improved scattering remainder from this cancellation would require
an estimate for the full frequency-localized source. The proof of
Proposition~\ref{prop:mass-difference} uses only physical projections.
\end{remark}

\subsection{Charge conservation for the cubic model}\label{sec:charge}
For the two-dimensional Soler interaction, the reality of
$\lambda(\bar\psi\psi)^2$ gives the exact conservation law
\eqref{eq:charge-2d}. In three dimensions
$\bar\psi\,\op(\psi)$ can be complex. For instance, for a nonzero
single channel choose a spinor $z$ such that $z^\dagger B_\Gamma z$
and $\bar z c_\Gamma$ are both nonzero, with
$B_\Gamma=\beta\Gamma$. Such $z$ exist since the two zero sets
have empty interior and are closed. Replacing $z$ by $e^{i\vartheta}z$
preserves the real bilinear and rotates the other factor, so the
imaginary part of the pairing need not vanish. Multiplication by a
nonzero, nonnegative smooth compactly supported scalar profile gives
the same conclusion for the integrated charge derivative. The estimate
\eqref{eq:charge-3d} covers arbitrary mixtures.

\section*{Acknowledgements}
Yunlong Zang is partially supported by the National Natural Science Foundation of China, Grant No.12101543, 
the Natural Science Foundation of Jiangsu Province of China, Grant No.BK20210786, 
the foundations of the projects "Jiangsu Provincial Double-Innovation Doctor Program", Grant No. JSSCBS20211061 
and "Golden Phoenix of the Green City Yang Zhou" to excellent PhD, Grant No. YZLYJFJH2021YXBS073.

\appendix
\section{Uniform extension at the hyperboloidal boundary}\label{app:H-ext}
This appendix supplies a scale-invariant extension construction and makes
explicit why the constant in Lemma~\ref{lem:Hsob} does not depend on the
foliation parameter $s$. Throughout $n\in\{2,3\}$, $s\ge3$, and
\[
 \Omega_s=B_{R_s}(0),\qquad R_s=\frac{s^2-1}{2},\qquad
 t_s(x)=\sqrt{s^2+|x|^2}.
\]
\begin{lemma}[Uniform ball-cap extension]\label{lem:cap-ext}
There exist numerical constants $c_*>0$, $C<\infty$, and a fixed enlargement
factor $A_*=8$ with the following property. For any $s\ge3$, $x_0\in\overline\Omega_s$,
and $t_0=t_s(x_0)$, put
\[
 \rho=c_*t_0,\qquad U=B(x_0,A_*\rho)\cap\Omega_s.
\]
Every $f\in H^2(U)$ has a local extension $\widetilde f\in H^2(B(x_0,\rho))$
agreeing with $f$ on $B(x_0,\rho)\cap\Omega_s$ and satisfying
\begin{equation}\label{eq:uniform-local-ext}
 \sum_{j=0}^2\rho^j\|\nabla^j\widetilde f\|_{L^2(B(x_0,\rho))}
 \le C\sum_{j=0}^2\rho^j\|\nabla^jf\|_{L^2(U)}.
\end{equation}
The constants are independent of $s,x_0$, and of the value of $R_s$.
\end{lemma}
\begin{proof}
The elementary identity
\[
 \sqrt{s^2+R_s^2}=\frac{s^2+1}{2}
\]
shows that for every $x_0\in\overline\Omega_s$,
\begin{equation}\label{eq:radius-ratio}
 \frac{R_s}{t_0}\ge \frac{R_s}{\sqrt{s^2+R_s^2}}
 =\frac{s^2-1}{s^2+1}\ge\frac45.
\end{equation}
Choose, for instance, $c_*=2^{-8}$. If the smaller ball $B(x_0,\rho)$ does
not meet $\partial\Omega_s$, restrict $f$ and no extension is necessary.
Otherwise work in radial coordinates $(r,\omega)$ centered at the origin.
On the collar $0\le h=r-R_s\le2\rho$ consider the maps
\[
 F_j(x)=\big(R_s-j(|x|-R_s)\big)\frac{x}{|x|},\qquad j=1,2 .
\]
By \eqref{eq:radius-ratio}, $4\rho\le5c_*R_s<R_s$, so the
two reflected radii are comparable to $R_s$ throughout this collar.
For $x\in V=B(x_0,\rho)\setminus\overline\Omega_s$ one has
$0<h\le\rho$ and $|F_j(x)-x|=(j+1)h\le3\rho$. Hence $F_j(V)\subset U$.
Define $\widetilde f=f$ inside and, on $V$, put
\begin{equation}\label{eq:radial-extension}
 \widetilde f((R_s+h)\omega)
 =3f((R_s-h)\omega)-2f((R_s-2h)\omega).
\end{equation}
The value matches since $3-2=1$. The outward radial derivative
matches since $-3+4=1$, and tangential derivatives agree by the
common value trace. Thus no surface distribution occurs in any
second derivative.

Write $F_j=(1+j)R_s\omega-jx$ and $Q=I-\omega\otimes\omega$.
Since $\partial_a\omega_c=Q_{ca}/r$, we have
\[
 \partial_a(F_j)_c=(1+j)R_s Q_{ca}/r-j\delta_{ca},\qquad
 \partial_b\partial_a(F_j)_c
 =-\frac{(1+j)R_s}{r^2}
   (Q_{cb}\omega_a+\omega_c Q_{ab}+Q_{ca}\omega_b).
\]
The radial eigenvalue is $-j$, and all $n-1$ tangential eigenvalues
equal $(R_s-jh)/(R_s+h)$. Thus
\[
 |DF_j|\le C,\qquad
 |\det DF_j|=j\left(\frac{R_s-jh}{R_s+h}\right)^{n-1}\simeq1,\qquad
 |D^2F_j|\le C/R_s .
\]
The maps are injective there. By the second-order chain rule and change
of variables,
\[
 \|\nabla^2(f\circ F_j)\|_{L^2(V)}
 \le C\big(\|\nabla^2 f\|_{L^2(U)}+
                R_s^{-1}\|\nabla f\|_{L^2(U)}\big).
\]
After multiplication by $\rho^2$ the last term is bounded by
$C\rho\|\nabla f\|_2$ since $\rho/R_s\le5c_*/4$.
The bounds at orders zero and one follow from the same change of
variables. This proves \eqref{eq:uniform-local-ext} for smooth
functions. To see the density step, contract $U$ toward an
interior point by a factor $1-\lambda$, with $0<\lambda<1$.
Convexity sends $\overline U$ a positive distance into $U$, so the
pullback is defined on a neighborhood of $\overline U$ and can be
mollified there. As $\lambda\downarrow0$ these pullbacks converge in
$H^2(U)$ by strong continuity of dilations on each $L^2$ derivative
(extended by zero for this comparison). Passing to the limit proves
the result for $H^2(U)$.
\end{proof}

\begin{proposition}[Boundary-uniform hyperboloidal Sobolev with explicit scaling]\label{prop:H-uniform-detail}
For $s\ge3$ and smooth $\phi$ on $\mathcal H_s^{\rm int}$,
\begin{equation}\label{eq:detailed-Hsob}
 t_s(x_0)^{n/2}|\phi(t_s(x_0),x_0)|
 \le C\sum_{|J|\le2}\|L^J\phi\|_{L_f^2(\mathcal H_s^{\rm int})}
 \quad(x_0\in\overline\Omega_s).
\end{equation}
No zero trace is imposed at $r=R_s$.
\end{proposition}
\begin{proof}
Set $f_s(x)=\phi(t_s(x),x)$ and $\rho=c_*t_0$. Extend it near $x_0$ by
Lemma~\ref{lem:cap-ext}. Scaling the $H^2\hookrightarrow L^\infty$ inequality
on the fixed unit ball gives
\begin{equation}\label{eq:pointscale}
 t_0^{n/2}|f_s(x_0)|
 \le C\sum_{j=0}^2t_0^j\|\nabla^j f_s\|_{L^2(U)},\qquad
 U=B(x_0,8c_*t_0)\cap\Omega_s.
\end{equation}
The bound is legitimate for $n=2,3$ because $2>n/2$. The function $x\mapsto t_s(x)$
is $1$-Lipschitz, so on $U$ one has $|t_s(x)-t_0|\le8c_*t_0$, hence $t_s(x)\simeq t_0$
with constants independent of $s$. Direct differentiation along the graph
gives
\begin{equation}\label{eq:graph-derivatives}
 \partial_{x_a}f_s=t^{-1}L_a\phi,
 \qquad\partial_{x_b}\partial_{x_a}f_s
 =t^{-2}L_bL_a\phi-x_bt^{-3}L_a\phi.
\end{equation}
Inserting \eqref{eq:graph-derivatives} into \eqref{eq:pointscale}
gives the local form
\begin{equation}\label{eq:local-cap}
 t_0^{n/2}|f_s(x_0)|
 \le C\sum_{|J|\le2}\|(L^J\phi)(t_s(\cdot),\cdot)\|_{L^2(U)},
 \qquad \sup_{x\in U}t_s(x)\le(1+8c_*)t_0 .
\end{equation}
Enlarge the $U$-norms to the full $\Omega_s$. This proves \eqref{eq:detailed-Hsob}
with a single constant valid for all $s\ge3$. The argument applies to every
component of a spinor and also to $f_s=h\psi_I$ and $f_s=A\psi_I$.
\end{proof}
\begin{remark}[Why the support assumption is unnecessary]
The extension allows arbitrary boundary trace at $r=R_s$.
Proposition~\ref{prop:gluing} accounts for the resulting flux
at $u=1$, which need not vanish.
\end{remark}

\section{Weighted propagation to the initial mixed leaf}\label{app:weighted-transfer}
The following proof tracks polynomial weights and repeated time derivatives,
which are required for the exterior commuted energies but are not furnished
by unweighted local well-posedness alone.
\begin{lemma}[Mass-uniform weighted finite-time energy]\label{lem:weighted-fixedtime}
Let $K_0=N+4\ge16$, $L=N+5$, $W(x)=\la x^L$, and
\[
 Y_{K_0}(t)^2:=\sum_{|\alpha|\le K_0}\|W\partial_x^\alpha\psi(t)\|_{L_x^2}^2.
\]
For either model \eqref{eq:models}, let a smooth solution from compactly
supported data exist on a flat time slab $[2,T]$, $T>2$. It satisfies
on that slab
\begin{equation}\label{eq:Y-diff}
 \frac{d}{dt}Y_{K_0}(t)\le C_{K_0,L}Y_{K_0}(t)+C_{K_0,L}Y_{K_0}(t)^{p_n},
\end{equation}
with a constant uniform over $m\in[0,1]$. In particular $Y_{K_0}(2)\le\varepsilon$ and sufficiently small $\varepsilon$ imply
\begin{equation}\label{eq:Y-control}
 \sup_{2\le t\le\min(5,T)}Y_{K_0}(t)\le C_{K_0,L}\varepsilon.
\end{equation}
\end{lemma}
\begin{proof}
Multiplying the Dirac equation by $\beta$ gives the Hermitian Hamiltonian system
\[
 \partial_t\psi=-\alpha^a\partial_a\psi-im\beta\psi+i\beta\mathcal N_n(\psi).
\]
Equation \eqref{eq:support} ensures that the weighted integrals are
finite from the start on each existing finite slab. The constants below use only logarithmic derivatives
of $W$ and Sobolev norms, and are independent of that support.
Translations commute with the linear part. For $\phi_\alpha=\partial_x^\alpha\psi$,
integration by parts yields the \emph{exact} weighted energy relation
\begin{align}\label{eq:weighted-ham-energy}
 \frac{d}{dt}\|W\phi_\alpha\|_2^2
 &=\int_{\R^n}\partial_a(W^2)\,\phi_\alpha^\dagger\alpha^a\phi_\alpha\dd x
 +2\operatorname{Re}\int_{\R^n}iW^2\phi_\alpha^\dagger\beta\partial_x^\alpha\mathcal N_n(\psi)\dd x.
\end{align}
The mass disappears because $\beta$ is Hermitian and $\operatorname{Re}(-im\phi^\dagger\beta\phi)=0$.
Since $|\nabla W|/W\le L$, the first term is bounded by $C_L\|W\phi_\alpha\|_2^2$.
The nonlinearities are polynomials of degree $p_n=2$ or $3$ in $\psi$ and
its conjugate. Put $W$ on a maximally differentiated factor and estimate
it in $L^2$.
Each remaining factor has order at most $\lfloor K_0/2\rfloor$ and
is bounded in $L^\infty$ by $CY_{K_0}$ by Sobolev embedding. This gives
\begin{equation}\label{eq:weighted-moser}
 \sum_{|\alpha|\le K_0}\|W\partial_x^\alpha\mathcal N_n(\psi)\|_2
 \le C_{K_0}Y_{K_0}(t)^{p_n}.
\end{equation}
Summing \eqref{eq:weighted-ham-energy} and applying Cauchy--Schwarz proves
\eqref{eq:Y-diff}, where $Y_{K_0}>0$. If $Y_{K_0}$ vanishes at any time,
uniqueness
forwards and backwards gives the zero solution. Comparison with the scalar ODE $y'=Cy+Cy^{p_n}$, whose solution
from sufficiently small data exists on $[2,5]$, proves
\eqref{eq:Y-control} on the already existing part of that interval.
This is an a priori estimate, not an existence assertion for the full
slab. The $H^4$ continuation argument of Lemma~\ref{lem:initial}
then ensures existence beyond $5$. All constants are independent of
the mass and the existing terminal time $T$.
\end{proof}

\begin{lemma}[Equation-derived time derivatives and the mixed-leaf data]\label{lem:weighted-trace-initial}
Under the hypotheses and smallness condition of
Lemma~\ref{lem:weighted-fixedtime}, for $q+|\alpha|\le N+2$,
\begin{equation}\label{eq:time-derivative-weight}
 \sup_{2\le t\le\min(5,T)}\|\la x^{L}\partial_t^q\partial_x^\alpha\psi(t)\|_2
 \le C_{N,L}\varepsilon.
\end{equation}
If in addition the existing interval reaches $T\ge5$, then
\begin{equation}\label{eq:transfer-final}
 E_N^H(3)+E_N^{\rm ext}(5)\le C_N\varepsilon^2,
\end{equation}
where both terms are evaluated on the mixed initial slice $\Sigma_3$.
\end{lemma}
\begin{proof}
Use the evolution equation to eliminate time derivatives.
More explicitly, each mixed derivative
$\partial_t^q\partial_x^\alpha\psi$ is a finite sum of products of
spatial derivatives of $\psi$ and $\overline\psi$ (or their components)
with total spatial order at most $q+|\alpha|$. Indeed, one time derivative replaces one factor by its spatial derivative,
a mass multiple, or a spatially differentiated polynomial. The product
rule in the last case redistributes the existing spatial derivatives.
More formally, on the spatial jets $U_\nu=\partial_x^\nu\psi$
the time derivative acts as a derivation with
\[
 U_\nu\longmapsto
 -\alpha^a U_{\nu+e_a}-im\beta U_\nu
       +i\beta\partial_x^\nu\op(\psi),
\]
and by the conjugate rule on conjugate jets. Applying it $q$ times
to $U_\alpha$ proves both the order count and polynomial dependence
of every coefficient on $m$. Every monomial has at least one input. Put $W$ on a highest-order factor as above. All other
factors are controlled in $L^\infty$ by \eqref{eq:Y-control}, so every
product is $O(\varepsilon)$ in weighted $L^2$ for $\varepsilon\le1$.
This proves \eqref{eq:time-derivative-weight} on the existing interval.
For the mixed-leaf trace assume from now on that $T\ge5$.

For $2\le t\le5$, every word $I$ of length $|I|\le N$ in translations and spinorial Lorentz generators satisfies
\begin{equation}\label{eq:word-fixedslab}
 |\widehat Z^I\psi(t,x)|
 \le C_N\sum_{0\le j\le|I|}\la x^{j}
 \sum_{q+|\alpha|=j}|\partial_t^q\partial_x^\alpha\psi(t,x)|.
\end{equation}
Indeed, write a word as a sum of $P_{I,q,\alpha}(t,x)
\partial_t^q\partial_x^\alpha$, with $j=q+|\alpha|$.
Induction on its length gives $\deg P_{I,q,\alpha}\le j$ because
a vector field differentiating $P$ does not increase its degree,
whereas a derivative falling on the unknown increases both the derivative
order and the coefficient degree by at most one. Constant spin terms
do not increase either degree. On $2\le t\le5$ this proves
\eqref{eq:word-fixedslab}.

On the exterior initial leaf $t=5$, $r\ge4$, we have $u=5-r$ and
$\sqrt{w(5-r)}\lesssim\la r^b=\la r^2$. Multiplying \eqref{eq:word-fixedslab}
by $\sqrt w$, using $|I|\le N$, and applying \eqref{eq:time-derivative-weight}
with $L=N+5$, gives
\[
 \sum_{|I|\le N}\|\sqrt{w(5-r)}\,\widehat Z^I\psi(5)\|_{L^2(r\ge4)}
 \le C_N\varepsilon.
\]

On the interior part of $\Sigma_3$ we have $|x|\le4$ and $3\le t_3(x)=\sqrt{9+|x|^2}\le5$.
A \emph{curved time trace} cannot be estimated merely by inserting $t=t_3(x)$
into a supremum of time-slice $L_x^2$ norms. Instead use the spare two
spatial derivatives in \eqref{eq:time-derivative-weight} and the standard
bounded-ball Sobolev embedding to get
\[
 \sup_{3\le t\le5}\sup_{|x|\le4}\sum_{|I|\le N}|\widehat Z^I\psi(t,x)|
 \le C_N\varepsilon.
\]
Since $A$ is positive and bounded, and $B_4$ has finite volume, this implies
$E_N^H(3)\le C_N\varepsilon^2$. Combining the two pieces proves \eqref{eq:transfer-final}.
\end{proof}
\begin{remark}[Precise role of the initial weight]
The exterior energy multiplies $\widehat Z^I\psi$ by $\sqrt w\sim\la r^b$.
A word of length $N$ has coefficient growth at most $\la r^N$ on a fixed
time slab. Therefore $\la r^{N+b}$ is the natural sufficient data weight
in this direct argument. The hypothesis $L=N+5$ leaves three powers beyond
the
$N+b=N+2$ needed for this trace.
\end{remark}

\section{Angular derivatives and endpoints of the cone trace}\label{app:cone-trace}
This appendix gives the high-order trace inequality in a way that does
not presume vanishing data at the lower endpoint $v_0(a)=2T_0-a$.
\begin{lemma}[An exterior constant-time trace with derivative bookkeeping]\label{lem:flat-detail}
Write $\kappa=(n-1)/2$ and $\ell=n-1$ (thus $(\kappa,\ell)=(1/2,1)$ for
$n=2$, and $(1,2)$ for $n=3$). For each $t\ge T_0=5$ and smooth $\phi$
on $\{r\ge t-1\}$,
\begin{equation}\label{eq:flat-detail}
 r^\kappa\sqrt{w(t-r)}|\phi(t,r\omega)|
 \le C\sum_{j=0}^{1}\sum_{|J|\le\ell}
 \|r^\kappa\sqrt{w(t-r)}\,\partial_r^j\Omega^J\phi(t)\|_{L^2([t-1,\infty)\times S^{n-1})},
\end{equation}
where lower-order terms in $\phi$ are harmlessly included on the right. The constant is uniform in $t$.
\end{lemma}
\begin{proof}
Put $f(r,\omega)=r^\kappa\sqrt w\,\phi$. Apply the one-dimensional $H^1([t-1,\infty))\hookrightarrow L^\infty$
inequality, followed by $H^\ell(S^{n-1})\hookrightarrow L^\infty(S^{n-1})$.
One can equivalently use the vector-valued embedding $H^1_rH^\ell_\omega\hookrightarrow L^\infty_{r,\omega}$.
The radial derivative obeys
\[
 \partial_r f=r^\kappa\sqrt w\,\partial_r\phi
 +\left(\frac\kappa r-\frac12\frac{w'(u)}{w(u)}\right)f.
\]
As $r\ge t-1\ge4$ and $|w'/w|\le C$, all coefficient factors are uniformly
bounded. The same holds after angular differentiations because $w$ and
$r$ have no angular dependence. Note that $\partial_r=\omega^a\partial_a$
and ordinary $\Omega_{ab}$ equals $\widehat\Omega_{ab}$ minus a bounded
spin matrix. Thus the norms on the right of \eqref{eq:flat-detail} are
controlled by the exterior high-order weighted energy of $\phi$ and its
commuting derivatives, with at most $\ell+1\le3$ extra derivatives.
\end{proof}

\begin{lemma}[High-order tangential cone trace including both endpoints]\label{lem:cone-detail}
For $n\in\{2,3\}$, $a\le1$, $T_0=5$, and $T\ge T_0$, let $v_0(a)=2T_0-a$
and $\kappa=(n-1)/2$. Suppose the commuted fluxes and exterior energies
through order $N$ obey
\[
 \sup_{a'\le1}w(a')\mathfrak F_N^T(a')\le M^2,
 \qquad\sup_{T_0\le t\le T}E_N^{\rm ext}(t)\le M^2.
\]
Then, for any $|I|\le N-3$, $v\in[v_0(a),2T-a]$, and $\omega\in S^{n-1}$,
\begin{equation}\label{eq:full-cone-pointwise}
 |P_-\psi_I(a,v,\omega)|\le CMv^{-n/2}\la{1-a}^{-1}.
\end{equation}
No additional trace norm at $v=v_0(a)$ is required.
\end{lemma}
\begin{proof}
Set $f_a(v,\omega)=r^\kappa P_-\psi_I(a,v,\omega)$ and $\ell=n-1$. For
$i<j$ and $\Sigma_{ij}=\frac12\alpha^i\alpha^j$ the two terms
$\Omega_{ij}\alpha^r=\omega_i\alpha^j-\omega_j\alpha^i$
and $[\Sigma_{ij},\alpha^r]=\omega_j\alpha^i-\omega_i\alpha^j$
cancel. Thus
\[
 \Omega_{ij}P_-+[\Sigma_{ij},P_-]=0,
 \qquad\widehat\Omega_{ij}(P_-\phi)=P_-\widehat\Omega_{ij}\phi.
\]
Equivalently,
\begin{equation}\label{eq:commuted-proj-angular}
 \Omega_{ij}(P_-\phi)=P_-\widehat\Omega_{ij}\phi-\Sigma_{ij}P_-\phi.
\end{equation}
For any smooth matrix $C(\omega)$ and any word $K$, the recursion is
\[
 \Omega_{ij}(C P_-\psi_K)
 =(\Omega_{ij}C-C\Sigma_{ij})P_-\psi_K+
      C P_-\widehat\Omega_{ij}\psi_K .
\]
This formula also applies to scalar angular coefficients times $I$.
It keeps the projection on the spinor in each summand.

Along each fixed direction $\omega$, $P_-(\omega)$ is constant in $u$ and $v$. Since
$L_r=\omega^iL_i=v\partial_v-a\partial_u$ on $C_a$ and
$\widehat L_r=\omega^i\widehat L_i=L_r-\alpha^r/2$, one obtains the \emph{exact} identity
\begin{equation}\label{eq:exact-generator-null}
 v\partial_v(P_-\phi)=P_-\widehat L_r\phi
 +aP_-\partial_u\phi-\frac12P_-\phi,
 \qquad\partial_u=\tfrac12(\partial_t-\omega^i\partial_i).
\end{equation}
Multiplication by $r^\kappa$ gives
\[
 v\partial_v(r^\kappa P_-\phi)=r^\kappa\left(P_-\widehat L_r\phi
 +aP_-\partial_u\phi+\Bigl[\frac{\kappa v}{2r}-\frac12\Bigr]P_-\phi\right).
\]
Take $\phi=\psi_I$ and expand $\widehat L_r=\omega^i\widehat L_i$ and
$\partial_u=(\partial_t-\omega^i\partial_i)/2$ on the right.
Each term now has the form $r^\kappa C P_-\psi_K$, with
$|K|\le|I|+1$. Since $v/r$ is bounded and independent of $\omega$,
the angular derivatives of $C$ through order $\ell$ are bounded by
$C_\ell(1+|a|)$. Each use of the recursion above increases
the word length by at most one and includes all derivatives of
$\omega^i$. The same recursion applies to $f_a$ itself. Finally,
$[v\partial_v,\Omega_{ij}]=0$ in these coordinates.
It follows that
\begin{align}\label{eq:highcone-L2}
 &\sum_{|J|\le\ell}\left(\|\Omega^Jf_a\|_{L^2(C_a)}
 +\|v\partial_v\Omega^Jf_a\|_{L^2(C_a)}\right)\notag\\
 &\hspace{16mm}\le C(1+|a|)\sum_{|K|\le|I|+\ell+1}
 \|r^\kappa P_-\psi_K\|_{L^2(C_a)}
 \le C(1+|a|)\mathfrak F_N^T(a)^{1/2}.
\end{align}
Here $L^2(C_a)$ means $L^2([v_0(a),2T-a]\times S^{n-1},\dd v\dd\omega)$.
The required derivative count is $|I|+\ell+1\le N$ (at most three
additional fields).

If $v\ge2v_0(a)$, the past dyadic interval $[v/2,v]$ is contained in the
known cone segment. The rescaled $H^1([1/2,1])$ inequality gives, for every
spherical Sobolev derivative $\Omega^Jf_a$,
\[
 \|\Omega^Jf_a(v)\|_{L^2_\omega}
 \le Cv^{-1/2}\big(\|\Omega^Jf_a\|_{L^2([v/2,v]\times S^{n-1})}
 +\|v'\partial_{v'}\Omega^Jf_a\|_{L^2([v/2,v]\times S^{n-1})}\big).
\]
Apply $H^\ell(S^{n-1})\hookrightarrow L^\infty$ and \eqref{eq:highcone-L2} to find
\begin{equation}\label{eq:farcone-final}
 |P_-\psi_I(a,v,\omega)|\le
 \frac{C(1+|a|)}{r^\kappa v^{1/2}}\mathfrak F_N^T(a)^{1/2}
 \le \frac{CM(1+|a|)}{r^\kappa v^{1/2}\sqrt{w(a)}}
 \le CMv^{-n/2}\la{1-a}^{-1},
\end{equation}
using $r\simeq v$ and $(1+|a|)/\sqrt{w(a)}\le C\la{1-a}^{-1}$ for $b=2$.

If $v_0(a)\le v<2v_0(a)$, the interval would begin before
the cone segment. In this case
\begin{equation}\label{eq:endpoint-geometry}
 v<2(2T_0-a)=4T_0-2a
 =(4T_0-2)+2(1-a)\le C_{T_0}\la{1-a}.
\end{equation}
Use Lemma~\ref{lem:flat-detail} at the current time $t=(v+a)/2$ to obtain
\begin{align}\label{eq:nearcone-final}
 |P_-\psi_I(a,v,\omega)|
 &\le|\psi_I(t,r\omega)|\le\frac{CM}{r^\kappa\sqrt{w(a)}}
 \le\frac{CM}{v^\kappa\la{1-a}^{b}}\notag\\
 &\le CMv^{-\kappa-1/2}\la{1-a}^{-1}
 =CMv^{-n/2}\la{1-a}^{-1},
\end{align}
since $v^{1/2}\le C\la{1-a}^{1/2}\le C\la{1-a}$ and $b=2$. Thus the initial endpoint is controlled
by the existing spacelike trace. The estimates in the two regimes combine
to \eqref{eq:full-cone-pointwise}.
\end{proof}

\begin{remark}[Flux normalization, high-order trace, and uniformity in mass]
The factors of $2$ in $J\cdot\mathrm du=2|P_-\psi_I|^2$ and
$\dd t=\frac12\dd v$ cancel. The trace uses translations, modified
boosts and rotations, and the spatial weight. The dimension enters
through the angular Sobolev order $\ell=n-1$ and the density
$r^{n-1}\dd v\dd\omega$. All bounds are independent of the mass.
\end{remark}

\section{Commuted currents for a change of mass}\label{app:mass}

We prove \eqref{eq:good-mass-difference} in Proposition~\ref{prop:mass-difference}.
A bound growing linearly with the time horizon would lose a power
of time if evaluated at the far edge of a full hyperboloid. We
therefore localize the hyperboloidal Sobolev estimate to a patch
whose time coordinate is comparable to the observation time.
Throughout this appendix the solutions are already global. We first
take the \emph{same} smooth compactly supported datum for both masses.
All estimates are independent of its support. We pass to general
data at the end.

\subsection{A current bound up to a prescribed time}
Use the continuous weight $\rho$ from \eqref{eq:rho}.
For a spacetime spinor $f$ let $f_I=\widehat Z^I f$ and define
\begin{align}
 \|f\|_{j,t}^2&=\sum_{|I|\le j}\int_{\R^n}\rho(t-r)|f_I(t,x)|^2\dd x,
 \label{eq:jet-norm}\\
 Q_j[f](T)^2&=\|f\|_{j,2}^2+
 \sum_{|I|\le j}\int_2^T\int_{\R^n}
 \rho(t-r)\,|S_I[f](t,x)|\dd x\dd t,\label{eq:Q-def}\\
 S_I[f]&=-2\operatorname{Im}\big(\overline{f_I}\,\D_m f_I\big).
 \notag
\end{align}
In \eqref{eq:jet-norm} all commutations precede restriction to the
slice. In particular, $\|f\|_{j,2}$ uses the time derivatives of $f$
at the initial time. The current source $S_I[f]$ is unchanged if $m$ is replaced by
any other real mass, since $\overline{f_I}f_I$ is real.

\begin{lemma}[Local control by the integrated current]\label{lem:Q}
Let $f$ be smooth with bounded spatial support on every finite time
interval. For $j\ge0$ and $T\ge2$,
\begin{equation}\label{eq:Q-control}
 \sup_{2\le t\le T}\|f\|_{j,t}
 \le Q_j[f](T)
 \le \|f\|_{j,2}+\int_2^T\|\D_m f\|_{j,t}\dd t.
\end{equation}
If $j\ge3$ and $|I|\le j-3$, then for $t\ge2$,
\begin{equation}\label{eq:Q-point}
 \|f_I(t)\|_\infty\le Ct^{-(n-1)/2}Q_j[f](2t),\qquad
 \|P_- f_I(t)\|_\infty\le Ct^{-n/2}Q_j[f](2t).
\end{equation}
\end{lemma}
\begin{proof}
Write $J^\mu[f_I]=\overline{f_I}\gamma^\mu f_I$.
The continuous, locally Lipschitz weight gives
\[
 \partial_\mu(\rho J^\mu[f_I])
     +2(-\rho')|P_-f_I|^2=\rho S_I[f].
\]
There is no surface term at $u=1$, and $-\rho'\ge0$ almost
everywhere. Integration up to any Lipschitz graph $t=g(x)$ with
$2\le g\le T$ and $\|\nabla g\|_\infty<1$ yields
\begin{equation}\label{eq:Q-graph}
 \sum_{|I|\le j}\int_{\R^n}\rho(g-r)
 f_I(g,x)^\dagger(I-\alpha\cdot\nabla g)f_I(g,x)\dd x
 \le Q_j[f](T)^2 .
\end{equation}
The graph density is nonnegative since
$(\alpha\cdot\nabla g)^2=|\nabla g|^2I$. Constant graphs give
the first inequality in \eqref{eq:Q-control}. Next, commutation
and Cauchy--Schwarz imply
\[
 \frac{\mathrm d}{\mathrm dT}Q_j[f](T)^2
 \le2\|f\|_{j,T}\|\D_m f\|_{j,T}
 \le2Q_j[f](T)\|\D_m f\|_{j,T}.
\]
Integrate after dividing by $2(Q_j[f](T)^2+\eta^2)^{1/2}$ and
let $\eta\downarrow0$ to obtain the second inequality.

For the pointwise estimates consider first $t\ge5$.
On the exterior, integration over $\{5\le\tau\le t,\ u\le a\}$
as in \eqref{eq:cone-stokes} yields, for every $a\le1$,
\[
 w(a)\mathfrak F_j^t[f](a)
 \le \|f\|_{j,5}^2+
 \sum_{|K|\le j}\int_5^t\int_{\R^n}\rho|S_K[f]|\dd x\dd\tau
 \le Q_j[f](t)^2 ,
\]
where $\mathfrak F_j^t[f]$ is \eqref{eq:flux} for $f$ through order $j$.
The exterior slice energies are bounded by the same quantity.
Lemmas~\ref{lem:flat-detail} and~\ref{lem:cone-detail} use only
these trace norms and at most three additional fields, so they
give \eqref{eq:Q-point} in the exterior.

For an interior point $(t,x_0)$ set $s=(t^2-|x_0|^2)^{1/2}$.
Here $s^2\ge2t-1\ge9$. In \eqref{eq:Q-graph} take
\[
 g(y)=\min\{t_s(y),2t\},\qquad t_s(y)=(s^2+|y|^2)^{1/2}.
\]
For fixed $t,s$ this graph is uniformly spacelike, with slope at
most $(1-s^2/(4t^2))^{1/2}$. On the patch
$U=B(x_0,8c_*t)\cap\Omega_s$ of \eqref{eq:local-cap} we have
$t_s(y)<2t$, $\rho=1$ and $I-\alpha\cdot\nabla g=A$.
Dropping the nonnegative complement, \eqref{eq:coercive} gives
\[
 \sum_{|K|\le j}\int_U
 \big(|hf_K|^2+|Af_K|^2\big)(t_s(y),y)\dd y
 \le 2 Q_j[f](2t)^2 .
\]
Apply \eqref{eq:local-cap} to $hf_I$ and $Af_I$, using the
commutations of Lemma~\ref{lem:interior-decay}. At $(t,x_0)$ this gives
$|hf_I|+|Af_I|\le Ct^{-n/2}Q_j[f](2t)$.
Since $s^2\ge2t-1$ and $P_- A=(1+r/t)P_-$, both bounds follow.
The cap has been cut at $2t$ because the full leaf may extend
to $T_s=(s^2+1)/2$ of order $t^2$.
For $2\le t\le5$, ordinary spatial $H^2$ embedding, $\rho\ge1$,
$|I|+2\le j$, and \eqref{eq:Q-control} suffice. The indicated powers
of $t$ are comparable to constants on that fixed slab.
\end{proof}

\subsection{Uniform bounds for the two solutions and their initial jets}
For either $\nu=m,m'$ one has
\begin{equation}\label{eq:Q-base}
 \sup_{T\ge2}Q_N[\psi_\nu](T)\le C\varepsilon .
\end{equation}
This is an immediate consequence of Proposition~\ref{prop:flat-top}:
\eqref{eq:flat-jet-top} bounds the weighted initial commuted norm
and \eqref{eq:absolute-source-top} bounds the absolute source integral
in the definition \eqref{eq:Q-def}. In particular, \eqref{eq:Q-base}
is established before the mass-difference estimates and does not use
scattering or any difference estimate.

The difference satisfies
\begin{equation}\label{eq:diff-jet}
 \D_m z=F_m-F_{m'}-(m-m')\psi_{m'},\qquad
 z(2)=0,\qquad \|z\|_{N,2}\le C\mu\varepsilon .
\end{equation}
For example, $\partial_t z(2)=-i(m-m')\beta\psi_0$, so the last
bound needs a separate argument. By the jet recursion of
Lemma~\ref{lem:weighted-trace-initial}, each mixed derivative at
$t=2$ of order at most $N$ is a polynomial in spatial jets of
$\psi_0$ and their conjugates with coefficients polynomial in $\nu$.
Subtract the two expansions \emph{at the same datum}. The coefficient
differences are $O(\mu)$ on $[0,1]$. For a term of order $d\le N$
in \eqref{eq:word-fixedslab}, the word coefficient and the weight
together cost at most $C\la x^{d+b}$. Put these powers on a
highest-order input in $L^2$, and put all other inputs in $L^\infty$
by \eqref{eq:data}. At least one input is present, proving the claim.

\subsection{Two successive derivative levels}
\begin{lemma}[Two-level commuted difference bound]\label{lem:two-level}
For the two global smooth solutions from a common compactly supported datum,
let $z=\psi_m-\psi_{m'}$, $\mu=|m-m'|$ and $q=N-3$. Then
\[
 Q_q[z](T)\le C\mu\varepsilon T,\qquad Q_N[z](T)\le C\mu\varepsilon T,
 \qquad T\ge2.
\]
The constants do not depend on the support radius. The lower level is
proved on every finite horizon before the upper-level estimate is used.
\end{lemma}
\begin{proof}
Let $Q_j(T)=Q_j[z](T)$ and $\kappa=(n-1)/2$. We first bound $Q_q$
with $q=N-3$. Each commuted product in $F_m-F_{m'}$ has one
difference factor by \eqref{eq:telescoping}. Through order $q$ all
undifferenced factors obey the ordinary estimate
$C\varepsilon t^{-\kappa}$ by Section~\ref{sec:bootstrap}. Putting
the difference in weighted $L^2$ and using $k_n\kappa=1$ gives
\[
 \|F_m-F_{m'}\|_{q,t}\le C\varepsilon^{k_n}t^{-1}Q_q(t).
\]
The mass term costs $\mu\|\psi_{m'}\|_{q,t}\le C\mu\varepsilon$
by \eqref{eq:Q-base}. Thus \eqref{eq:Q-control} and
\eqref{eq:diff-jet} imply, with $\theta=C\varepsilon^{k_n}\le1/2$,
\begin{equation}\label{eq:Q-low}
 Q_q(T)\le C\mu\varepsilon T+
 \theta\int_2^T Q_q(t)\frac{\dd t}{t},
 \qquad Q_q(T)\le C'\mu\varepsilon T.
\end{equation}
Indeed, $M(T)=\sup_{2\le t\le T}Q_q(t)/t$ is finite on compact
intervals, and the first bound gives $M(T)\le C\mu\varepsilon+\theta M(T)$.
By \eqref{eq:Q-point} at this lower level,
\begin{equation}\label{eq:z-low}
 \|z_J(t)\|_\infty\le C\mu\varepsilon t^{1-\kappa},
 \qquad z_J=\widehat Z^J z,\quad |J|\le q-3 .
\end{equation}

Now commute through order $N$. If every undifferenced factor
has order at most $q$, put $z_J$ in weighted $L^2$ as before.
Otherwise one undifferenced factor has at least $q+1=N-2$
derivatives. The total number left for all other factors is at
most two. Put that high-order factor in weighted $L^2$ using
\eqref{eq:Q-base}. Put $z_J$ in $L^\infty$ using \eqref{eq:z-low},
which is available since $2\le q-3$ for $N\ge12$. The remaining
$k_n-1$ factors cost $C(\varepsilon t^{-\kappa})^{k_n-1}$. Thus
\begin{align}
 \|F_m-F_{m'}\|_{N,t}
 &\le C\varepsilon^{k_n}t^{-1}Q_N(t)
 + C\varepsilon(\mu\varepsilon t^{1-\kappa})
                  (\varepsilon t^{-\kappa})^{k_n-1}\notag\\
 &\le C\varepsilon^{k_n}t^{-1}Q_N(t)
 +C\mu\varepsilon^{p_n} .\label{eq:Q-highsource}
\end{align}
Only the already established bound for $Q_q(2t)$ enters
\eqref{eq:z-low}. The integral inequality for $Q_N(T)$ involves
$Q_N(t)$ solely at $t\le T$. In fact, by \eqref{eq:Q-control},
\eqref{eq:diff-jet} and \eqref{eq:Q-highsource},
\[
 Q_N(T)\le C\mu\varepsilon+
 C\mu(\varepsilon+\varepsilon^{p_n})(T-2)
 +C\varepsilon^{k_n}\int_2^T Q_N(t)\frac{\dd t}{t}.
\]
The same supremum argument as in \eqref{eq:Q-low}, with
$\varepsilon_0$ chosen small enough for both derivative levels, gives
\begin{equation}\label{eq:Q-high}
 Q_N(T)\le C\mu\varepsilon T\qquad(T\ge2).
\end{equation}
There is no upper-level future-time quantity in this estimate: the lower
level was proved for arbitrary $T$ before \eqref{eq:z-low} was inserted.
\end{proof}

\subsection{Completion of the projected difference estimate}
The spatial translations in \eqref{eq:Q-control} recover
\eqref{eq:solution-mass-difference}. For $|\alpha|\le N-3$, the
second half of \eqref{eq:Q-point} with $j=N$ now gives
\[
 \|P_-\partial_x^\alpha z(t)\|_\infty
 \le C t^{-n/2}Q_N(2t)
 \le C\mu\varepsilon t^{1-n/2}.
\]
This is \eqref{eq:good-mass-difference}. In particular all derivatives
needed in the differentiated bilinear admit the projected bound,
even when a single input carries all $q$ translations.

Finally, take one approximating sequence from
Section~\ref{sec:approximation} for both masses. On each fixed
finite interval the solutions converge strongly in $C_tH^{N+4}_x$
at each mass. Thus spatial derivatives through order $q$ converge
both in $L^2$ and uniformly in $x$. Multiplication by $P_-$ is
bounded for $r>0$. Both \eqref{eq:solution-mass-difference} and
\eqref{eq:good-mass-difference} pass to the limit
with the same constants. This completes the proof of
Proposition~\ref{prop:mass-difference}.

\end{document}